\documentclass[11pt,reqno]{amsart}
\usepackage{array}
\usepackage[utf8]{inputenc}
\usepackage[T1]{fontenc}
\usepackage{lmodern}
\usepackage{graphicx}
\graphicspath{ {./images/} }
\usepackage[pagewise]{lineno}
\usepackage{mathtools,amsthm,amssymb}
\usepackage{xcolor}
\usepackage[normalem]{ulem}
\usepackage{epigraph}
\usepackage{enumitem}
\usepackage{verbatim}
\usepackage[colorlinks=true, linkcolor=blue, citecolor=blue]{hyperref}
\usepackage{cleveref}

\usepackage[margin=1in]{geometry} 
\usepackage{stmaryrd}

\theoremstyle{plain}
\newtheorem{theorem}{Theorem}[section]
\newtheorem{lemma}[theorem]{Lemma}
\newtheorem{proposition}{Proposition}[section]

\theoremstyle{definition}

\theoremstyle{remark}
\newtheorem{remark}{Remark}[section]

\numberwithin{equation}{section}

\allowdisplaybreaks 
\newcommand*{\R}{\mathbb{R}}
\newcommand*{\e}{\mathbf{e}}

\makeatletter
\def\@tocline#1#2#3#4#5#6#7{\relax
	\ifnum #1>\c@tocdepth 
	\else
	\par \addpenalty\@secpenalty\addvspace{#2}%
	\begingroup \hyphenpenalty\@M
	\@ifempty{#4}{%
		\@tempdima\csname r@tocindent\number#1\endcsname\relax
	}{%
		\@tempdima#4\relax
	}%
	\parindent\z@ \leftskip#3\relax \advance\leftskip\@tempdima\relax
	\rightskip\@pnumwidth plus4em \parfillskip-\@pnumwidth
	#5\leavevmode\hskip-\@tempdima
	\ifcase #1
	\or\or \hskip 1em \or \hskip 2em \else \hskip 3em \fi%
	#6\nobreak\relax
	\dotfill\hbox to\@pnumwidth{\@tocpagenum{#7}}\par
	\nobreak
	\endgroup
	\fi}
\makeatother

		\title[Axisymmetric Chemotaxis--Navier--Stokes System]{Global well-posedness, decay rates, and asymptotic profiles
for the three-dimensional axisymmetric chemotaxis--Navier--Stokes system without swirl}

\author[Jaewook Ahn]{Jaewook Ahn$^{\dagger}$}
\author[Kyungkeun Kang]{Kyungkeun Kang$^{\ddagger}$}
\author[Dongkwang Kim]{Dongkwang Kim$^{\S}$}

\address{$^{\dagger}$ Department of Mathematics, Dongguk University,
Seoul, Republic of Korea.}

\address{$^{\ddagger}$ School of Mathematics \& Computing (Mathematics),
Yonsei University,
Seoul, Republic of Korea.}

\address{$^{\S}$ Department of Mathematical Sciences,
Ulsan National Institute of Science and Technology (UNIST),
Ulsan, Republic of Korea.}

\email[Jaewook Ahn]{jaewookahn@dgu.ac.kr}
\email[Kyungkeun Kang]{kkang@yonsei.ac.kr}
\email[Dongkwang Kim]{dkkim@unist.ac.kr}

\begin{document}

\begin{abstract}
This paper investigates the global well-posedness and asymptotic behavior of a chemotaxis--Navier--Stokes system with signal consumption in three dimensions.
Here $\rho$, $c$, and $u$ denote the cell density, chemical concentration,
and fluid velocity, respectively.
Assuming that the potential $\phi$ is axisymmetric and the tensor-valued sensitivity $S$ is compatible with axial rotations, we prove global classical solvability for suitably regular axisymmetric initial data with swirl-free velocity under an explicit condition relating the large-density behavior of the sensitivity to the initial chemical concentration.
Under additional integrability assumptions on the initial scalar data $\rho_0$ and $c_0$, we derive quantitative temporal decay rates for the resulting global solutions. The decay rates of \(\rho\) and \(c\) are of the expected order, coinciding with the corresponding heat-equation rates.
When $\nabla\phi=\phi_0\e_3$ with $\phi_0>0$, we also identify the asymptotic profiles of $(\rho,c,u)$, provided that the initial scalar data have finite second moments and
$\phi_0\int_{\mathbb{R}^3}\rho_0(x)dx$ is sufficiently small. The leading-order asymptotic profiles of $\rho$ and $u$ are given by self-similar solutions of the viscous Boussinesq system, while that of $c$ is described by a self-similar convection-diffusion solution driven by the corresponding fluid profile.\end{abstract}

\maketitle 
\noindent\textbf{\textup{2020} Mathematics Subject Classification.} {35B40, 35K45, 35Q35, 92C17}\\
\noindent \textbf{Keywords.}{\, chemotaxis-fluid system; global solvability; axisymmetric solutions; temporal decay; self-similar asymptotics}
 \smallskip

	\section{Introduction}
We consider the three-dimensional chemotaxis--Navier--Stokes system of consumption type
\begin{equation}\label{main}
\begin{cases}
	\rho_{t}+u\cdot\nabla\rho=\Delta\rho-\nabla\cdot (\rho S(x,\rho,c)\nabla c),\\
	c_{t}+u\cdot\nabla c=\Delta c-\rho c,\\
	u_{t}+u\cdot\nabla u+\nabla p=\Delta u+\rho\nabla\phi,\quad 	\nabla\cdot u=0,\\
\end{cases}
\quad\text{ in }\,\R^3\times(0,\infty).
\end{equation}
Here $\rho=\rho(x,t)$ and $c=c(x,t)$ denote the cell density and the chemical concentration, while $u=u(x,t)$ and $p=p(x,t)$ are the velocity and pressure of an incompressible fluid. The tensor $S:\R^3\times[0,\infty)^2\to\R^{3\times3}$ describes the chemotactic response, and $\phi:\R^3\to\R$ is a prescribed forcing potential. The version of this system with scalar sensitivity is motivated by continuum models of aerobic bacteria in which oxygen consumption, directed swimming, and buoyancy-driven flow interact; see Tuval et al.\ \cite{tuval_bacterial_2005}. We study the whole-space problem with linear consumption \(-\rho c\) and allow a class of tensor-valued sensitivities compatible with axial rotations, including anisotropic and rotational chemotactic responses.

In a chemotaxis--consumption system, the cells deplete the signal that directs their motion. The consumption term provides a maximum principle for the chemical concentration, while the control of the cell density depends on estimates for the chemotactic flux. The interaction between consumption, diffusion, and sensitivity is therefore central to the regularity theory. For constant scalar sensitivity in bounded domains, Tao \cite{tao_boundedness_2011} proved global bounded classical solvability when the initial chemical concentration is sufficiently small. For arbitrary positive data in three-dimensional bounded convex domains, Tao and Winkler \cite{tao_eventual_2012} constructed global weak solutions that become classical after a finite time and converge uniformly to a spatially homogeneous equilibrium. Lankeit and Winkler \cite{lankeit2025Chemotaxisconsumptioninteraction} subsequently established weak solvability, eventual smoothness, and stabilization on general smooth bounded domains in arbitrary dimension.

When the cells and the chemical are transported by a fluid, the density also enters the fluid equation through the forcing term. For scalar sensitivities, global classical solvability of the
two-dimensional chemotaxis--Navier--Stokes system on smooth bounded convex
domains was established in \cite{winkler_global_2012}, while global weak solvability in three dimensions was obtained in \cite{winkler_global_2016}, under appropriate structural assumptions. Eventual smoothness and stabilization of eventual energy solutions in the three-dimensional Navier--Stokes setting were obtained in \cite{winklerHowFarChemotaxisDriven2017}. In the whole space, Duan, Lorz, and Markowich \cite{duanGlobalSolutionsCoupled2010} proved global existence for small Sobolev perturbations of constant states in three dimensions. Chae, Kang, and Lee \cite{chae2014GlobalExistence} established global classical solvability and decay under a small initial chemical concentration for the two-dimensional Navier--Stokes system and the three-dimensional Stokes system. Global weak solutions to the three-dimensional whole-space chemotaxis--Navier--Stokes system with constant scalar sensitivity were constructed in \cite{he2017Globalexistence,kang2022GlobalWeak}.

Nonlinear diffusion provides another mechanism for controlling
chemotactic aggregation. For the chemotaxis--Stokes system with
scalar sensitivity and porous-medium diffusion $\Delta\rho^m$ in
smooth bounded convex domains of $\R^3$, Tao and Winkler
\cite{taoLocallyBoundedGlobal2013} constructed global weak solutions
that are bounded on every finite time interval when $m>8/7$.
In the same geometric setting, Winkler
\cite{winklerGlobalExistenceStabilization2018} established uniform
boundedness and stabilization of global weak solutions for $m>9/8$.
For the whole-space problem in $\R^3$ with constant scalar
sensitivity and linear consumption, Chung, Kang, and Kim
\cite{chungGLOBALEXISTENCEWEAK2014} obtained global weak solutions
to the chemotaxis--Stokes system for $m>7/6$, and global weak
solutions bounded on every finite time interval for $m\ge5/4$.
In this setting, Chung and Kang
\cite{chungExistenceGlobalSolutions2016} established global weak
solvability for every $m>1$ in the Navier--Stokes case and obtained
global weak solutions bounded on every finite time interval for
$m>9/8$ in the Stokes case. In the latter case, Chung,
Hwang, Kang, and Kim \cite{chung2017Holdercontinuity} obtained
global weak solutions with H\"older regularity for $m>9/8$.

For tensor-valued sensitivities, the effects of diffusion and density-dependent sensitivity have also been studied. In two-dimensional bounded domains, Ishida \cite{ishidaGlobalExistenceBoundedness2015} obtained global bounded weak solutions to the chemotaxis--Navier--Stokes system with porous-medium diffusion for every $m>1$. In three-dimensional bounded domains, Wang and Cao \cite{wang2015Globalclassical} proved global classical solvability of the chemotaxis--Stokes system with linear diffusion under the bound $|S(x,\rho,c)|\le C(1+\rho)^{-\alpha}$ for $\alpha>1/6$, and Zhou \cite{zhou2019Boundednesschemotaxis} obtained global uniformly bounded classical solutions for every $\alpha>0$. For bounded tensor sensitivities and nonlinear diffusion, Winkler \cite{winklerBoundednessLargeTime2015} established global bounded weak solutions for $m>7/6$ in three-dimensional bounded convex domains. Subsequent results in \cite{winklerChemotaxisStokesInteractionVery2022} cover every $m>1$ in this setting. For the full Navier--Stokes coupling in bounded domains of dimensions two and three, Cao and Lankeit \cite{caoGlobalClassicalSmalldata2016} proved global classical solvability and exponential convergence for small perturbations of a positive constant density, with small initial chemical concentration and velocity.

Axisymmetry without swirl permits global regularity for suitably
regular data in the three-dimensional Navier--Stokes and Euler
equations \cite{ukhovskii1968Axiallysymmetric}. This structure also applies to systems in which the fluid is coupled to a transported scalar. An example is the viscous Boussinesq system
\begin{equation}\label{eq_Boussi}
\begin{cases}
	\bar{\rho}_{t}+u\cdot\nabla\bar{\rho}=\Delta\bar{\rho},\\
	u_{t}+u\cdot\nabla u+\nabla p=\Delta u+\bar{\rho} \e_3,\quad
	\nabla\cdot u=0.
\end{cases}
\end{equation}
Hmidi and Rousset \cite{hmidi2010Globalwellposedness} established global well-posedness for axisymmetric data with swirl-free velocity. The relation to \eqref{main} is particularly direct under constant vertical forcing. Indeed, if \(\nabla\phi=\phi_0\e_3\) and the chemotactic flux is absent, then, after the rescaling \(\bar\rho=\phi_0\rho\), the density and velocity equations reduce to the viscous Boussinesq system \eqref{eq_Boussi}.

Axisymmetric chemotaxis--fluid systems have been investigated in several related settings.
Zhang and Zheng \cite{zhang2021Globalwellposedness} established
global well-posedness for an axisymmetric chemotaxis--Navier--Stokes
system with unit scalar sensitivity and a cubic source
$\rho(1-\rho)(\rho-a)$ in the density equation, where
$0<a<1/2$.
 For porous-medium diffusion, Chen, Zhao, and Zhang \cite{chen2022Globalexistence} obtained global axisymmetric weak solutions for diffusion exponent $m\in[5/3,2]$, and Li and Zhang \cite{li2026AxisymmetricWeak} subsequently established global weak existence for diffusion exponents greater than $7/6$.

The decay and asymptotic profiles of global solutions have also
been studied. Chae, Kang, and Lee \cite{chae2016AsymptoticBehaviors} identified Gaussian asymptotics for the cell density and vorticity of a two-dimensional chemotaxis--consumption--fluid system with small data, with convergence on expanding diffusive spatial regions. 
Takeuchi \cite{takeuchi2025AsymptoticBehavior} studied global mild solutions and their large-time behavior in dimensions \(N\ge3\) under a small-data condition in scaling-invariant Lorentz spaces.

 For the three-dimensional viscous Boussinesq equations, Karch and Prioux \cite{karch2008Selfsimilarity} constructed small self-similar
solutions in scaling-invariant pseudomeasure spaces and established
their asymptotic stability. Their construction includes the flow
generated by a Dirac mass in the temperature and zero initial velocity.
Under their smallness and asymptotic compatibility assumptions, this
flow describes the large-time behavior of solutions with integrable
temperature data of the same mass.
For suitably small and spatially localized data, Brandolese and
Schonbek \cite{brandolese2012LargeTime} showed that a nonzero total
temperature yields growth of the velocity in $L^2$, even though its
$L^\infty$ norm decays. 

We study global regularity and large-time behavior for
axisymmetric solutions of \eqref{main} with swirl-free velocity.
We first establish the global existence of a unique regular solution in three dimensions under an explicit  condition relating the large-density behavior of the chemotactic sensitivity to the initial chemical concentration
(Theorem~\ref{THM1}).
With integrable scalar data, we derive algebraic
decay for solutions, with an improved velocity decay rate under uniform gravity
$\nabla\phi=\phi_0\e_3$, $\phi_0>0$ (Theorem~\ref{THM2}).
Under this forcing, we identify the leading-order self-similar profiles, provided that the initial scalar data have finite second moments and $\phi_0 M$ is sufficiently small, where $M$ denotes the total cell mass (Theorem~\ref{THM3}).


\subsection{Axisymmetric framework and local well-posedness}
Let $(r, \theta, z)$ be cylindrical coordinates in $\R^3$, with $r=\sqrt{x_1^2+x_2^2}$ and orthonormal basis $\{\e_r, \e_\theta, \e_z\}$. Denote rotation about the $z$-axis through angle $\alpha$
by $\mathcal R_\alpha$.
A vector field $v$ and a scalar function $f$ are axisymmetric if
\[
v(\mathcal R_\alpha x)=\mathcal R_\alpha v(x),\qquad
f(\mathcal R_\alpha x)=f(x)
\quad\text{ for all }\,\alpha\in[0,2\pi),\ x\in\R^3.
\]
We then write $f=f(r,z)$. 
An axisymmetric vector field is without swirl if
$v\cdot\e_\theta=0$, equivalently
$v=v^r(r,z)\e_r+v^z(r,z)\e_z$.

\medskip \noindent\textbf{Structural assumptions.} 
To preserve the axisymmetric structure and guarantee sufficient regularity of the solutions, we impose the following assumptions on the given functions $S$ and $\phi$: for an integer $m\ge 3$,
\begin{align}
\label{cond_S}
& S\in C^m\cap W^{m,\infty}
(\R^3\times[0,\infty)^2;\R^{3\times3}), \\
\label{cond_S2} 
&S(\mathcal{R}_\alpha x,\xi,\eta)=\mathcal{R}_\alpha S(x,\xi,\eta)\mathcal{R}^T_\alpha\, \text{ in }\, \R^3\times [0,\infty)^2 \quad\text{for all }\alpha\in[0,2\pi),\\ 
\label{cond_phi}
&\nabla\phi\in W^{m-1,\infty}(\R^3;\R^3),\quad \phi(x)=\phi(r,z)\quad\text{for all } x\in\R^3.
\end{align}

\begin{remark}\label{rem1}
The condition \eqref{cond_S} is assumed for the sake of simplicity. For local well-posedness, it suffices to assume that $S$ is of class $C^m$ and satisfies a uniform bound with respect to $x$ on any compact subset $K\subset[0,\infty)^2$:
\[
\sup_{(\xi, \eta)\in K}\sum_{0\le |l|+j+k\le m}\|\partial_x^l \partial_\xi^j\partial_\eta^k S(\cdot,\xi,\eta)\|_{L^\infty}<\infty.
\]
\end{remark}

\begin{remark}\label{rem2}
For $r>0$, condition \eqref{cond_S2} is equivalent to
\[
S(x, \xi, \eta)=\mathcal{R}_\theta\tilde{S}(r,z,\xi,\eta)\mathcal{R}_\theta^T,
\]
 Typical examples of $S$ covered by this framework include:
\begin{itemize}
    \item \textbf{Scalar Sensitivity:} $S(x,\xi,\eta)=S_0(r,z,\xi,\eta) \mathbb{I}_{3\times 3}$, where $S_0$ is a scalar function and $\mathbb{I}_{3\times 3}$ is the identity matrix. This recovers the standard isotropic sensitivity used in classical Keller--Segel models.
    \item \textbf{Horizontally Isotropic Sensitivity:} $S=\mathrm{diag}(s_h,s_h,s_v)$, where $s_h$ and $s_v$ depend only on $(r,z,\xi,\eta)$. This allows the chemotactic sensitivities in the horizontal ($s_h$) and vertical directions ($s_v$) to differ. 
  \item \textbf{Rotational Sensitivity:}
    A canonical example has $\tilde{S}_{12}=-s_\omega$,
    $\tilde{S}_{21}=s_\omega$, and $\tilde{S}_{33}=1$,
    with all other entries zero.
    Here $s_\omega$ is a scalar function depending only on $(r,z,\xi,\eta)$.
    Such a skew-symmetric component may generate an azimuthal component of the chemotactic flux while remaining compatible with the axisymmetric structure of the scalar equations.
\end{itemize}
\end{remark}
Under these structural assumptions, we have the following local
well-posedness result and blow-up criterion for axisymmetric
solutions with swirl-free velocity.
The proof is given in Appendix~\ref{app:local}.

\begin{proposition}[Local well-posedness and blow-up criterion]\label{local}
Let $m\ge 3$ and assume that conditions \eqref{cond_S}--\eqref{cond_phi} hold. Then, for any initial data $(\rho_0,c_0,u_0)$ satisfying 
\begin{equation}\label{initial}
\begin{cases}
\rho_0,c_0\ge0,\quad
\rho_0,c_0\not\equiv0,\quad
\nabla\cdot u_0=0
\quad\text{ in }\,\R^3;\\
(\rho_0, c_0, u_0)\in X_m:=H^{m-1}(\R^3)\times H^{m}(\R^3)\times H^{m}(\R^3;\R^3);\\
\text{$\rho_0, c_0$ are axisymmetric, and $u_0$ is axisymmetric without swirl,}
\end{cases}
\end{equation}
there exist a maximal existence time $T_{\max}\in(0,\infty]$ and a unique regular solution $(\rho,c,u)$ to \eqref{main} in $\R^3\times(0,T_{\max})$ such that:
(i) $\rho$ and $c$ are nonnegative;
(ii) $\rho, c$ are axisymmetric and $u$ is axisymmetric without swirl;
(iii) the solution belongs to the following regularity class for any $T<T_{\max}$:
\[
\begin{aligned}
(\rho,c,u)&\in L^\infty(0,T;X_m),\\
(\nabla\rho,\nabla c,\nabla u)&\in L^2(0,T;X_m),\\
(\partial_t\rho,\partial_t c,\partial_t u)&\in L^\infty(0,T;X_{m-2}).
\end{aligned}
\]
Moreover, if $T_{\max}<\infty$, then
\begin{equation}\label{blowup}
\sup_{0<t<T_{\max}}
\big(\|\rho(\cdot,t)\|_{L^2(\R^3)}
+\|u(\cdot,t)\|_{L^6(\R^3)}\big)=\infty.
\end{equation}
\end{proposition}

\subsection{Main results}
We first state the existence result of the global regular solution in the framework of Proposition~\ref{local}.
\begin{theorem}\label{THM1}
Assume that \eqref{cond_S}--\eqref{cond_phi} hold for some $m\ge 3$, and that the sensitivity tensor $S$ satisfies
\begin{equation}\label{cond_S3}
|S(x,\xi,\eta)|\le \chi(\xi)\quad\text{for all }(x,\xi,\eta)\in\R^3\times [0,\infty)^2
\end{equation}
with some continuous function $\chi:[0,\infty)\to[0,\infty)$.
For any $\gamma>0$, provided that $\chi$ satisfies the condition
\begin{equation}\label{assumechi}
    \limsup_{\xi\to\infty}\chi(\xi)<\frac{\pi}{\sqrt{2}\gamma},
\end{equation}
and given any initial data $(\rho_0, c_0, u_0)$ satisfying \eqref{initial} along with
\begin{equation}\label{assume_c0}
\|c_0\|_{L^\infty(\R^3)}\le\gamma,
\end{equation}
there exists a unique global regular solution $(\rho,c,u)$ of \eqref{main} in the regularity class of Proposition~\ref{local}  for any $T\in(0,\infty)$. 
\end{theorem}

\begin{remark}\label{rem:classical_regularity}
\begin{enumerate}[label=(\roman*)]
\item The global regular solution is classical for $t>0$; the $C^{2,1}$-regularity is guaranteed via standard parabolic and Stokes regularity theories. Specifically, the global solution satisfies $(\rho, c, u)\in C^{2,1}(\R^3\times(0,\infty))\cap C^0(\R^3\times[0,\infty))$.
\item The assumption on $\chi$ covers scenarios where $\chi(\xi)\to 0$ as $\xi\to\infty$, including the typical choice $\chi(\xi)=(1+\xi)^{-\alpha}$ with $\alpha>0$. Furthermore, if $\chi$ is bounded, global existence follows when
$\|c_0\|_{L^\infty}$ is sufficiently small.
\item
The axisymmetric chemotaxis--fluid results in \cite{chen2022Globalexistence,zhang2021Globalwellposedness,li2026AxisymmetricWeak} require the support of the potential to be disjoint from the symmetry axis and to have compact projection onto that axis. Theorem~\ref{THM1} imposes only the axisymmetry and regularity conditions in \eqref{cond_phi} on the potential. In particular, it allows a uniform vertical gravitational field. Moreover, \eqref{main} has linear diffusion and no logistic source, whereas the models studied in those references involve nonlinear diffusion or a cubic source.

\end{enumerate}
\end{remark}

In the next theorem, we derive temporal decay estimates for the global solution under the additional assumption $\rho_0,c_0\in L^1(\R^3)$. In the case of a uniform gravitational field, namely $\nabla\phi=\phi_0\e_3$, the decay rate of the fluid velocity can be improved.

\begin{theorem}\label{THM2}
Suppose that the assumptions of Theorem~\ref{THM1} are satisfied, and that additionally
\begin{equation}\label{assume_L1}
\int_{\R^3} \rho_0 dx=: M<\infty \quad\text{ and }\quad \int_{\R^3} c_0 dx<\infty.
\end{equation}
Then, there exists a constant $C_1>0$ such that the global regular solution of \eqref{main} satisfies, for all $t>0$,
\begin{gather}
\|\rho(\cdot,t)\|_{L^\infty(\R^3)}+\|c(\cdot,t)\|_{L^\infty(\R^3)}\le C_1(1+t)^{-\frac{3}{2}},\label{eq1_thm2}\\
\|u(\cdot,t)\|_{L^\infty(\R^3)}\le C_1(1+t)^{-\frac{1}{4}}.\label{eq2_thm2}
\end{gather}

Moreover, if one assumes a uniform gravitational field $\nabla\phi=\phi_0\e_3$ for some constant $\phi_0>0$, then there exists a constant $C_2>0$ such that, for all $t>0$,
\begin{equation}\label{eq1_thm3}
\|u(\cdot,t)\|_{L^\infty(\R^3)}\le C_2(1+t)^{-\frac{1}{2}}.
\end{equation}
\end{theorem}

\begin{remark}\label{rem6}
The decay rates for $\rho$ and $c$ in \eqref{eq1_thm2} match the optimal
$L^1$--$L^\infty$ decay rate of the linear heat equation in three dimensions.
 This suggests that the chemotactic and consumption terms do not alter the \textit{diffusion-dominated asymptotic behavior} of $\rho$ and $c$ at the level of upper bounds.

In contrast, the enhanced temporal decay of the fluid velocity $u$
in \eqref{eq1_thm3} is consistent with a \textit{buoyancy-driven regime}
under a uniform gravitational field.
At the level of decay rates, the formal ODE balance
$u_t\approx\rho\nabla\phi$, together with $u(t)\to0$ as $t\to\infty$,
suggests that the $O(t^{-3/2})$ decay of $\rho$ corresponds to an
$O(t^{-1/2})$ decay of $u$.
\end{remark}

 We next identify the asymptotic profile under a smallness condition on $\phi_0M$.
To this end, let us consider the following elliptic system in the similarity variable $y\in\R^3$:
\begin{equation}\label{prof-RU1}
\begin{cases}
   -\Delta_y \bar{R}-\frac{1}{2} \nabla_y \cdot (y \bar{R})+\bar{U} \cdot \nabla_y \bar{R}=0, \\
   -\Delta_y \bar{Q}-\frac{1}{2} \nabla_y \cdot (y \bar{Q})+\bar{U} \cdot \nabla_y \bar{Q}=0, \\
   -\Delta_y \bar{U}-\frac{1}{2} (y\cdot\nabla_y) \bar{U}-\frac{1}{2} \bar{U}+\bar{U} \cdot \nabla_y \bar{U}+\nabla_y \bar{P}=\phi_0 \bar{R} \mathbf{e}_3,\quad\nabla_y \cdot \bar{U}=0.
\end{cases}
\end{equation}
The first, third, and fourth equations in \eqref{prof-RU1} are the stationary self-similar profile equations associated with the viscous Boussinesq system \eqref{eq_Boussi}, with forcing coefficient $\phi_0$.
The second equation describes the corresponding convection-diffusion profile for the chemical concentration.

Now we are ready to state the last main result.
\begin{theorem}\label{THM3}
Suppose that the assumptions of Theorem~\ref{THM2} hold with $\nabla\phi=\phi_0\e_3$. Assume additionally that 
\begin{equation}\label{assume_moment1}
\int_{\R^3}|x|^2\rho_0(x) dx<\infty\quad\text{and }\ \quad  \int_{\R^3} |x|^2 c_0(x)dx<\infty.
\end{equation}
Then there exists a constant $\Lambda>0$, independent of $\phi_0$
and the initial data,  such that, if
$
\phi_0M\le\Lambda,
$
then the global regular solution $(\rho,c,u)$ of \eqref{main} satisfies the following asymptotics
\[
\begin{aligned}
(1+t)^\frac{3}{2}\left\Vert\rho(\cdot,t)-\frac{1}{(1+t)^\frac{3}{2}} \bar{R}\Big( \frac{\cdot}{\sqrt{1+t}} \Big)
\right\Vert_{L^\infty(\R^3)}&\rightarrow 0,\\
(1+t)^\frac{3}{2}\left\Vert c(\cdot,t)-\frac{1}{(1+t)^\frac{3}{2}} \bar{Q}\Big( \frac{\cdot}{\sqrt{1+t}} \Big)
\right\Vert_{L^\infty(\R^3)}&\rightarrow 0,\\
(1+t)^\frac{1}{2} \left\Vert u(\cdot, t)-\frac{1}{(1+t)^\frac{1}{2}} \bar{U}\Big( \frac{\cdot}{\sqrt{1+t}} \Big)
\right\Vert_{L^\infty(\R^3)}&\rightarrow 0
\end{aligned}
\]
as $t \to \infty$, where $(\bar{R},\bar{Q},\bar{U})$ solves  \eqref{prof-RU1} with $\int_{\R^3}\bar R dy=M$,
$\int_{\R^3}\bar Q dy=M_\infty:=\lim_{t\to\infty}
\int_{\R^3}c(x,t) dx>0$, and $\bar U\not\equiv0$,
in the sense of Lemma~\ref{lem:profile}.
\end{theorem}

\begin{remark}\label{rem7}
The convergence in Theorem~\ref{THM3} holds as $t\to\infty$, without passage to a subsequence.
\end{remark}

We briefly outline the main steps in the proofs of these results.
The proof of Theorem~\ref{THM1} combines weighted density estimates with axisymmetric vorticity estimates.
For Theorem~\ref{THM2}, weighted energy estimates, interpolation, and Moser iteration yield the scalar decay rates,
while the modified vorticity equation provides the sharper velocity decay under constant gravity.
For Theorem~\ref{THM3}, we construct the stationary profile by a contraction argument
and compare it with the rescaled solution using semigroup estimates in similarity variables.
The convergence argument exploits the decaying chemotactic and consumption terms
and the eventual entry of the rescaled velocity into a small $L^6$-ball when $\phi_0M$ is sufficiently small.
These properties allow us to close the difference estimates by absorption.
Higher-order decay estimates then yield the stated $L^\infty$ convergence.

\medskip\noindent\textbf{Notation.} 
Throughout this paper, $C$ and $C_i$, $i=1,2,\dots$, denote generic positive constants that may change from line to line. The notation $C(a,b,\dots)$ emphasizes the dependence of the generic constant on specific parameters $a, b, \dots$. Unless stated otherwise, generic constants may depend on the structural functions $S, \chi, \phi$ and the initial data, even when such dependence is not explicitly indicated. For simplicity, we use $\|f\|_{L^p}$ to denote either
$\|f\|_{L^p(\R^3)}$ or $\|f\|_{L^p(\R^3;\R^3)}$, as appropriate.

\section{Preliminaries}
\subsection{Vorticity formulation for axisymmetric flows}
The analysis of both global existence and long-time behavior relies on the geometric structure of axisymmetric flows without swirl. Applying the curl operator to the equation for $u$ in \eqref{main}, we obtain the vorticity equation for $\omega:=\nabla\times u$,
\begin{equation}\label{eq_vorticity}
\partial_t\omega+u\cdot\nabla\omega-\Delta\omega=\omega\cdot\nabla u+\nabla\times (\rho\nabla\phi).
\end{equation}
Due to the axisymmetry and the absence of swirl, the vorticity takes the form $\omega=\omega_\theta(r,z,t) \e_\theta$, where $\omega_\theta=\partial_z u^r-\partial_r u^z$. Consequently, the vector Laplacian and the vortex stretching term simplify to
\[
\Delta\omega=\big(\Delta\omega_\theta-\frac{\omega_\theta}{r^2}\big) \e_\theta, \quad \omega\cdot\nabla u=\frac{u^r}{r}\omega_\theta\e_\theta.
\]
Regarding the external force, recalling that $\nabla\times\nabla\phi=0$, we have $\nabla\times (\rho\nabla\phi)=\nabla\rho \times\nabla\phi$. A direct computation in cylindrical coordinates thus yields
\[
   \nabla\times (\rho\nabla\phi)=(\partial_r\rho \e_r+\partial_z\rho \e_z)\times(\partial_r \phi \e_r+\partial_z \phi \e_z)=(\partial_z\rho \partial_r \phi-\partial_r\rho \partial_z \phi)\e_\theta.
\]
Inserting these identities into \eqref{eq_vorticity}, we see that $\omega_\theta$ satisfies
\begin{equation}\label{eq_omega}   \partial_t\omega_\theta+u\cdot\nabla\omega_\theta-\Delta\omega_\theta+\frac{\omega_\theta}{r^2}=\frac{u^r}{r}\omega_\theta+(\partial_z\rho \partial_r \phi-\partial_r\rho \partial_z \phi).
\end{equation}
Accordingly, the evolution of the quantity $\Gamma:=\omega_\theta / r$ is governed by
\begin{equation}\label{eq_Gamma}    \partial_t\Gamma+u\cdot\nabla\Gamma-\big(\Delta\Gamma+\frac{2}{r}\partial_r \Gamma\big)=\frac{1}{r}(\partial_z\rho \partial_r \phi-\partial_r\rho \partial_z \phi).
\end{equation}
Since $|\omega_\theta/r|$ is controlled by $|\nabla\omega|$ for an axisymmetric vorticity field, the assumption $u_0\in H^m$ with $m\ge3$ ensures that $\Gamma_0:=\Gamma(\cdot,0)\in L^2$.
Inspired by \cite{miao2013GlobalWellposedness}, we introduce a modified quantity $
\widetilde{\Gamma}:=\Gamma-\frac{1}{2}\rho\partial_z\phi
$ adapted to our system.
Using the equations for $\rho$ and $\Gamma$ given in \eqref{main} and \eqref{eq_Gamma} respectively, we find that $\widetilde{\Gamma}$ satisfies
\begin{equation}\label{eq2_lem_Gamma1}
\begin{aligned}
    \widetilde{\Gamma}_t-\big(\Delta+\frac{2}{r}\partial_r \big) \widetilde{\Gamma}+u\cdot\nabla\widetilde{\Gamma} 
&=\nabla\rho\cdot\nabla(\partial_z\phi)+\frac{1}{2}\rho\Delta(\partial_z\phi)\\
&\quad+\frac{1}{2}\nabla\cdot (\rho S \nabla c) \partial_z\phi+\frac{1}{r}\partial_z(\rho \partial_r\phi)-\frac{1}{2} u\cdot\nabla(\partial_z\phi)\rho.
\end{aligned}
\end{equation}

We next establish two interpolation estimates for $\Gamma$ that will be used in the subsequent analysis.  
Here, the function $\widehat{f}(\xi)=\int_{\R^3} f(y) e^{-i y\cdot\xi} dy$ denotes the Fourier transform of $f$.

\begin{lemma}\label{lem_Gamma}
There exists $C>0$ such that
\begin{gather}
    \|\Gamma\|_{L^2} \le \|\nabla\Gamma\|_{L^2}^\frac{1}{2} \|\omega\|_{L^2}^\frac{1}{2},\label{ineq_Gamma_omega}\\
    \|\Gamma\|_{L^2} \le C \|\nabla\Gamma\|_{L^2}^\frac{2}{3}\|u\|_{L^2}^\frac{1}{3}.\label{ineq_Gamma_u}
\end{gather}
\end{lemma}

\begin{proof}
Let $x_h=(x_1, x_2, 0)$ and $\nabla_h=(\partial_{x_1}, \partial_{x_2}, 0)$.
Since $\nabla_h\cdot x_h=2$ and $|x_h\Gamma|=|\omega|$,
integration by parts and H\"older's inequality give
\[
\int_{\R^3} |\Gamma|^2 dx
=-\int_{\R^3} \Gamma (\nabla_h\Gamma\cdot x_h) dx
\le \|\nabla\Gamma\|_{L^2}\|\omega\|_{L^2},
\]
which results in \eqref{ineq_Gamma_omega}.

To prove \eqref{ineq_Gamma_u}, note that
$\widehat\omega=(-i\partial_{\xi_2}\widehat\Gamma,
i\partial_{\xi_1}\widehat\Gamma,0)$.
Since $|\xi|^2\widehat u=i\xi\times\widehat\omega$ and
$\xi\cdot\widehat\omega=0$, Plancherel's theorem gives
\begin{equation}\label{eq1_Gamma}
\int_{\R^3}\frac{|\nabla_{\xi_h}\widehat\Gamma|^2}{|\xi|^2}d\xi
=\int_{\R^3}|\widehat u|^2d\xi
=(2\pi)^3\|u\|_{L^2}^2,
\end{equation}
where $\xi_h=(\xi_1,\xi_2)$.
Let $\psi_R(\xi)=\psi(|\xi|/R)$, where
$\psi\in C_c^\infty([0,\infty))$, $0\le\psi\le1$,
$\psi=1$ on $[0,1]$, and $\mathrm{supp}(\psi)\subset[0,2]$.
We decompose the $L^2$-norm of $\Gamma$ as
\[
    (2\pi)^3 \|\Gamma\|_{L^2}^2=\|\widehat\Gamma\|_{L^2}^2=\int_{\R^3} |\widehat{\Gamma}|^2 (1-\psi_R^2) d\xi+\int_{\R^3} |\widehat{\Gamma}|^2 \psi_R^2 d\xi.
\]
The high-frequency integral satisfies
$\int|\widehat\Gamma|^2(1-\psi_R^2)d\xi
\le(2\pi)^3R^{-2}\|\nabla\Gamma\|_{L^2}^2$.
For the low-frequency integral, integration by parts using
$\nabla_{\xi_h}\cdot\xi_h=2$, followed by \eqref{eq1_Gamma}, yields
\[
\begin{aligned}
\int_{\R^3}|\widehat\Gamma|^2\psi_R^2d\xi&=-\frac{1}{2} \int_{\R^3} \nabla_{\xi_h}\big(|\widehat{\Gamma}|^2\big) \cdot \xi_h \psi_R^2 d\xi-\int_{\R^3} |\widehat{\Gamma}|^2 \psi_R (\nabla_{\xi_h} \psi_R \cdot \xi_h) d\xi\\
&\le\int_{\R^3}|\widehat\Gamma|\,
|\nabla_{\xi_h}\widehat\Gamma|\,|\xi_h|\psi_R^2d\xi+\frac{C}{R^2}
\int_{\R^3}|\xi|^2|\widehat\Gamma|^2d\xi\\
&\le CR\|\nabla\Gamma\|_{L^2}\|u\|_{L^2}
+\frac{C}{R^2}\|\nabla\Gamma\|_{L^2}^2.
\end{aligned}
\]
Here we used $|\xi_h|\le2R$ on $\mathrm{supp}(\psi_R)$ and
$|\nabla_{\xi_h}\psi_R\cdot\xi_h|\le C|\xi|^2/R^2$
on $\mathrm{supp}(\nabla\psi_R)$.
Thus
$\|\Gamma\|_{L^2}^2
\le C(R^{-2}\|\nabla\Gamma\|_{L^2}^2
+R\|\nabla\Gamma\|_{L^2}\|u\|_{L^2})$
for every $R>0$.
Optimizing in $R$ proves \eqref{ineq_Gamma_u}.
\end{proof}

\subsection{Auxiliary ODE lemmas}
We briefly recall standard ODE results that are used in this manuscript.

\begin{lemma}\label{lem_Riccati}
Let $A_1, A_2$, and $A_3$ be positive constants satisfying $4A_1A_3-A_2^2>0.$ Then there exists a unique solution $w(\xi):[0,\xi_{\max})\to[0,\infty)$ to the initial value problem
\begin{equation}\label{eq1_Riccati}
    w'(\xi)=A_1w(\xi)^2+A_2w(\xi)+A_3, \quad w(0)=0,
\end{equation}
such that $w(\xi)\nearrow\infty$ as $\xi\to\xi_{\max}$ which is given by
\begin{equation}\label{eq2_Riccati}
    \xi_{\max}=\frac{2}{\sqrt{4A_1A_3-A_2^2}} \tan^{-1}\bigg(\frac{\sqrt{4A_1A_3-A_2^2}}{A_2}\bigg).
\end{equation}

\end{lemma}
\begin{proof}
Since $A_1,A_2,A_3>0$, the unique local solution of
\eqref{eq1_Riccati} is strictly increasing.
Separation of variables gives
$\xi=\int_0^{w(\xi)}(A_1s^2+A_2s+A_3)^{-1} ds$.
Hence $w(\xi)\nearrow\infty$ as $\xi\to\xi_{\max}$, where
$\xi_{\max}=\int_0^\infty(A_1s^2+A_2s+A_3)^{-1} ds$.
Evaluating this integral yields \eqref{eq2_Riccati}.
\end{proof}

\begin{lemma}\label{lem_ODI}
Let $T \in (0, \infty]$. Suppose that $y\in C^1([0,T))$ is a nonnegative function satisfying 
\begin{equation}\label{eq1_ODI}
y'(t)+C_1 (1+t)^\beta y^\alpha(t) \le C_2 (1+t)^{-\kappa}\quad \text{ for a.e. }\,t \in (0,T),
\end{equation}
where $C_1, C_2>0$, $\alpha>1$, and $\beta, \kappa \in \R$. Define 
$
d:=\min\left\{\frac{\beta+1}{\alpha-1}, \frac{\beta+\kappa}{\alpha}\right\}.
$
Then there exists a constant $M=M(y(0),C_1,C_2,\alpha,\beta,\kappa)>0$ such that 
\[
y(t) \le M (1+t)^{-d}\quad \text{ for all }\,t \in [0,T).
\]
\end{lemma}
\begin{proof}
Let $z(t):=M(1+t)^{-d}$, where $M>0$ is chosen so that
$M\ge y(0)$ and $C_1M^\alpha-M|d|\ge C_2$.
Such a choice is possible since $\alpha>1$.
By the definition of $d$, we have
$\beta-d\alpha\ge-d-1$ and $\beta-d\alpha\ge-\kappa$.
Consequently,
\[
\begin{aligned}
z'(t)+C_1 (1+t)^\beta z^\alpha(t)
&=-Md(1+t)^{-d-1}+C_1M^\alpha(1+t)^{\beta-d\alpha}\\
&\ge (C_1M^\alpha-M|d|)(1+t)^{\beta-d\alpha}\\
&\ge C_2(1+t)^{-\kappa}.
\end{aligned}
\]
Since $z(0)\ge y(0)$, the standard ODE comparison principle gives
$y(t)\le z(t)$ for all $t\in[0,T)$.
\end{proof}

\section{Global existence: Proof of Theorem~\ref{THM1}}\label{sec3}

Throughout the sequel, we assume $m\ge 3$ and that the hypotheses of Proposition~\ref{local} are satisfied. Specifically, we suppose that \eqref{cond_S}--\eqref{cond_phi} hold and that the initial data $(\rho_0,c_0,u_0)$ comply with \eqref{initial}.
Let $T_{\max}$ denote the maximal existence time and $(\rho,c,u)$ be the corresponding axisymmetric regular solution of \eqref{main} in $\R^3\times(0,T_{\max})$ provided by Proposition~\ref{local}.

In this section we let $\gamma>0$ and suppose that the conditions \eqref{cond_S3}--\eqref{assume_c0} hold. 
\subsection{Energy estimates}
We first derive a weighted $L^2$-estimate for $\rho$. 
This is the only step in the proof where the condition \eqref{assumechi} is used.

\begin{lemma}\label{lem_L2}
There exist a function $\varphi \in C^2([0,\gamma])$ with $\varphi(c) \ge 1$ and constants $K, \epsilon_0>0$ such that, for all $t\in(0,T_{\max})$,
\begin{equation}\label{eq1_lem1-1_new}
    \frac{d}{dt}\int_{\R^3}\rho^2 \varphi(c)dx+\epsilon_0\int_{\R^3}\varphi(c)|\nabla\rho|^2 dx+\epsilon_0\int_{\R^3}\rho^2|\nabla c|^2 dx \le K\int_{\R^3}|\nabla c|^2 dx.
\end{equation}
\end{lemma}

\begin{proof}
By the maximum principle applied to the equation for $c$ in \eqref{main},
we have $\|c(\cdot, t)\|_{L^\infty}\le \gamma$
for all $t\in(0,T_{\max})$.
 By the hypothesis \eqref{assumechi}, we can fix a sufficiently small constant $\sigma>0$ such that $\tilde{K}:=\limsup_{\xi\to\infty}\chi(\xi)+\sigma$  satisfies $\frac{\pi}{\sqrt{2\tilde{K}^2+4\sigma}}>\gamma$. By the definition of the limit superior, there exists $R>0$ such that $\chi(\xi) \le \tilde{K}$ for all $\xi \ge R$.

For $\eta\in(1,2)$, set
\[
A_1(\eta):=\frac{4}{\eta}-1,\quad
A_2(\eta):=\Big(\frac{4}{\eta}-2\Big)\tilde K,\quad
\text{and}\quad
A_3(\eta):=\frac{1}{\eta}\tilde K^2+\sigma.
\]
These constants are positive, and
$4A_1A_3-A_2^2
=4(\frac{3}{\eta}-1)\tilde K^2
+4(\frac{4}{\eta}-1)\sigma>0$.
By Lemma~\ref{lem_Riccati}, the solution $w$ of \eqref{eq1_Riccati}
has blow-up time $c_{\max}(\eta)$ given by \eqref{eq2_Riccati}, with
\[
\lim_{\eta\nearrow2}c_{\max}(\eta)
=\frac{\pi}{\sqrt{2\tilde K^2+4\sigma}}>\gamma.
\]
Fix $\eta<2$ sufficiently close to $2$ that
$c_{\max}(\eta)>\gamma$, and define
$\varphi(c):=\exp\big(\int_0^c w(s)ds\big)$.
Then $\varphi\in C^2([0,\gamma])$, $\varphi\ge1$,
$\varphi'\ge0$, and
\begin{equation}\label{phi_cond_applied}
    \varphi''(c)=\frac{4}{\eta}\frac{\varphi'(c)^2}{\varphi(c)}+\Big(\frac{4}{\eta}-2\Big)\tilde{K}\varphi'(c)+\frac{1}{\eta}\tilde{K}^2 \varphi(c)+\sigma \varphi(c) \quad \text{for all } c \in [0, \gamma].
\end{equation}

Multiplying the equation for $\rho$ in \eqref{main} by $2\rho \varphi(c)$ and the equation for $c$ by $\rho^2 \varphi'(c)$, and integrating over $\R^3$, we observe that the divergence-free condition $\nabla\cdot u=0$ ensures that the convection terms exactly sum to $-\int_{\R^3} u\cdot\nabla(\rho^2 \varphi(c)) dx=0$. Applying integration by parts to the remaining diffusion and chemotaxis terms yields
\begin{equation}\label{energy_expand}
\begin{aligned}
    &\frac{d}{dt}\int_{\R^3}\rho^2 \varphi(c) dx+2\int_{\R^3} \varphi(c) |\nabla\rho|^2 dx+\int_{\R^3} \rho^2 \varphi''(c) |\nabla c|^2 dx+\int_{\R^3} \rho^3 c \varphi'(c) dx \\
    &\quad=2\int_{\R^3} \rho\varphi(c) \nabla\rho\cdot\Big(S \nabla c-2\frac{\varphi'(c)}{\phi(c)}\nabla c\Big) dx+2\int_{\R^3} \rho^2 \varphi'(c) \nabla c\cdot(S \nabla c) dx.
\end{aligned}
\end{equation}
Since $\varphi'\ge0$, the last term on the left-hand side
is nonnegative.
Young's inequality and $\eta<2$ give the pointwise estimate
\[
\begin{aligned}
&2\rho\varphi(c)\nabla\rho\cdot
\Big(S\nabla c-2\frac{\varphi'(c)}{\varphi(c)}\nabla c\Big)
+2\rho^2\varphi'(c)\nabla c\cdot(S\nabla c)\\
&\quad\le\eta\varphi(c)|\nabla\rho|^2
+\rho^2|\nabla c|^2
\bigg[
\frac{4}{\eta}\frac{(\varphi')^2}{\varphi}
+\Big(\frac{4}{\eta}-2\Big)|S|\varphi'
+\frac{1}{\eta}|S|^2\varphi
\bigg].
\end{aligned}
\]
 Substituting the above estimates into \eqref{energy_expand}, combined with the bound $|S(\cdot,\rho,c)|\le \chi(\rho)$ in \eqref{cond_S3}, we deduce
\[
    \frac{d}{dt}\int_{\R^3}\rho^2 \varphi(c) dx+(2-\eta)\int_{\R^3} \varphi(c) |\nabla\rho|^2 dx \le \int_{\R^3} \rho^2 |\nabla c|^2 \mathcal{H}(\rho, c) dx,
\]
where 
\[
    \mathcal{H}(\rho, c):=\frac{4}{\eta}\frac{(\varphi'(c))^2}{\varphi(c)}+\Big(\frac{4}{\eta}-2\Big)\chi(\rho)\varphi'(c)+\frac{1}{\eta}(\chi(\rho))^2\varphi(c)-\varphi''(c).
\]
On the set $\{\rho\ge R\}$, we have $\chi(\rho)\le\tilde K$.
Consequently, \eqref{phi_cond_applied} and $\varphi(c)\ge1$ give
$\mathcal{H}(\rho,c)\le-\sigma\varphi(c)\le-\sigma$.

On $\{\rho<R\}$, we have $|S| \le \|\chi\|_{L^\infty(0,R)}$.
Since $\varphi, \varphi'$, and $\varphi''$ are uniformly bounded
on $[0,\gamma]$, there exists $C_R>0$ such that
$\mathcal{H}(\rho,c)\le C_R$ in this region.
Thus,
$\rho^2(\mathcal{H}(\rho,c)+\sigma)\le(C_R+\sigma)R^2=:K$.
Therefore, with $\epsilon_0:=\min\{2-\eta,\sigma\}>0$,
we obtain \eqref{eq1_lem1-1_new}.
\end{proof}

The following lemma is a direct consequence of Lemma~\ref{lem_L2}.
\begin{lemma}\label{t1lem_energy}
There exists $C>0$ such that, for all $t\in(0,T_{\max})$,
\begin{gather}
\|\rho(\cdot,t)\|_{L^2}^2
+\int_0^t\|\nabla\rho(\cdot,s)\|_{L^2}^2 ds
+\int_0^t\|\rho\nabla c(\cdot,s)\|_{L^2}^2 ds
\le C,\label{eq1_t1lem_energy}\\
\|u(\cdot,t)\|_{L^2}\le C(1+t),
\qquad
\int_0^t\|\nabla u(\cdot,s)\|_{L^2}^2 ds
\le C(1+t)^2.\label{eq2_t1lem_energy}
\end{gather}
\end{lemma}
\begin{proof}
Let $K$ be as in Lemma~\ref{lem_L2}.
Testing the equation for $c$ in \eqref{main} against $2Kc$ and using
\eqref{eq1_lem1-1_new}, we obtain
\begin{equation}\label{eq3_lem1-2}
\begin{aligned}
    \frac{d}{dt} \Big[\int_{\R^3}\rho^2\varphi(c)dx+K\int_{\R^3} c^2 dx \Big]&+\epsilon_0\int_{\R^3}\varphi(c)|\nabla\rho|^2dx\\
    &+\epsilon_0\int_{\R^3}\rho^2|\nabla c|^2 dx+K\int_{\R^3}|\nabla c|^2 dx\le 0.
    \end{aligned}
\end{equation}
For $t\in(0,T_{\max})$, integrating this over $(0, t)$ and employing the fact that $\varphi\ge 1$ then yields the desired results.

To establish \eqref{eq2_t1lem_energy}, we test the equation for $u$ in \eqref{main} by $u$ and apply H\"older's inequality:
\begin{equation}\label{eq3_lem_u_L2}
\begin{aligned}
\frac{1}{2}\frac{d}{dt}\int_{\R^3}|u|^2 dx+\int_{\R^3}|\nabla u|^2 dx &=\int_{\R^3}\rho u\cdot\nabla\phi dx\le  C\|\rho\|_{L^2}\|u\|_{L^2}.
\end{aligned}
\end{equation}
It follows that
$
\frac{d}{dt}\|u(\cdot,t)\|_{L^2}
\le C\|\rho(\cdot,t)\|_{L^2},
$
and hence
 $\|u(\cdot,t)\|_{L^2}\le C(1+t)$.
Integrating \eqref{eq3_lem_u_L2} over $(0,t)$ again implies
\[
\int_0^t\|\nabla u\|_{L^2}^2 ds\le\frac{1}{2}\|u_0\|_{L^2}^2+C\int_0^t\|\rho\|_{L^2}\|u\|_{L^2}ds,
\]
which yields the desired result.
\end{proof}

\subsection{Vorticity estimates and fluid regularity}
Relying on Lemma ~\ref{t1lem_energy}, we   obtain $L^2$-estimates for $\Gamma$ via control of $\widetilde{\Gamma}$.

\begin{lemma}\label{lem_Gamma2}
There exists $C>0$ such that, 
for all $t\in(0,T_{\max})$,
\begin{equation}\label{eq1_lem_Gamma2}
   \|\Gamma(\cdot,t)\|_{L^2} \le C(1+t).
\end{equation}
\end{lemma}

\begin{proof}
Multiplying \eqref{eq2_lem_Gamma1} by $\widetilde{\Gamma}$ and integrating over $\R^3$ yields 
\begin{equation}\label{eq2_lem_Gamma2}
\begin{aligned}
    &\frac{1}{2}\frac{d}{dt}\int_{\R^3} |\widetilde{\Gamma}|^2 dx+\int_{\R^3} |\nabla\widetilde{\Gamma}|^2 dx-\int_{\R^3}\frac{1}{r}\partial_r|\widetilde{\Gamma}|^2 dx \\
&\quad=\int_{\R^3}\nabla\rho\cdot\nabla(\partial_z\phi) \widetilde{\Gamma} dx+\frac{1}{2}\int_{\R^3}\rho\Delta(\partial_z\phi) \widetilde{\Gamma} dx+\frac{1}{2}\int_{\R^3}\nabla\cdot(\rho S \nabla c)\partial_z\phi \widetilde{\Gamma} dx\\
    &\qquad+\int_{\R^3}\frac{1}{r}\partial_z(\rho\partial_r\phi)\widetilde{\Gamma} dx-\frac{1}{2}\int_{\R^3} u\cdot\nabla(\partial_z\phi)\rho\widetilde{\Gamma} dx.
\end{aligned}
\end{equation}
Observe first that
$-\int_{\R^3}\frac{1}{r}\partial_r|\widetilde{\Gamma}|^2 dx
=2\pi\int_{-\infty}^\infty |\widetilde\Gamma(0,z)|^2dz \ge 0$.
For the linear terms on the right-hand side, employing integration
by parts and using \eqref{cond_S} and \eqref{cond_phi}, we estimate
\[
\begin{aligned}
&\int_{\R^3}\nabla\rho\cdot\nabla(\partial_z\phi) \widetilde{\Gamma} dx+\frac{1}{2}\int_{\R^3}\rho\Delta(\partial_z\phi) \widetilde{\Gamma} dx+\frac{1}{2}\int_{\R^3}\nabla\cdot(\rho S \nabla c)\partial_z\phi \widetilde{\Gamma} dx+\int_{\R^3}\frac{1}{r}\partial_z(\rho\partial_r\phi)\widetilde{\Gamma} dx \\
    &\quad=-\int_{\R^3}\rho\nabla(\partial_z\phi)\cdot\nabla\widetilde{\Gamma} dx-\frac{1}{2}\int_{\R^3}\rho\Delta(\partial_z\phi) \widetilde{\Gamma} dx-\frac{1}{2}\int_{\R^3}\rho(S \nabla c)\cdot\nabla(\partial_z\phi)\widetilde{\Gamma} dx \\
    &\qquad-\frac{1}{2}\int_{\R^3}\rho\partial_z\phi (S \nabla c)\cdot\nabla\widetilde{\Gamma} dx-\int_{\R^3}\rho \frac{\partial_r\phi}{r}\partial_z \widetilde{\Gamma} dx \\
      &\quad\le C(\|\rho\|_{L^2}+\|\rho\nabla c\|_{L^2})\|\nabla\widetilde{\Gamma}\|_{L^2}+C(\|\rho\|_{L^2}+\|\rho\nabla c\|_{L^2})\|\widetilde{\Gamma}\|_{L^2}.
\end{aligned}
\]
Applying Young's inequality and using the $L^2$-bound for $\rho$ in \eqref{eq1_t1lem_energy} to the first part yields
\[
C(\|\rho\|_{L^2}+\|\rho\nabla c\|_{L^2})\|\nabla\widetilde{\Gamma}\|_{L^2} \le \frac{1}{8}\|\nabla\widetilde{\Gamma}\|_{L^2}^2+C\|\rho\nabla c\|_{L^2}^2+C.
\]
For the second part, using the definition $\widetilde\Gamma=\Gamma-\frac{1}{2}\rho\partial_z\phi$ and the interpolation inequality \eqref{ineq_Gamma_omega}, we deduce
\begin{equation}\label{ineq1_lem_Gamma2}
\begin{aligned}
\|\widetilde{\Gamma}\|_{L^2}&\le C(\|\nabla\widetilde{\Gamma}\|_{L^2}^\frac{1}{2}+\|\nabla\rho\|_{L^2}^\frac{1}{2}+\|\rho\|_{L^2}^\frac{1}{2})\|\omega\|_{L^2}^\frac{1}{2}+C\|\rho\|_{L^2}.
\end{aligned}
\end{equation}
Combined with Young's inequality, \eqref{eq1_t1lem_energy}, and the fact that $\|\omega\|_{L^2}=\|\nabla u\|_{L^2}$, this yields
\[
\begin{aligned}
 C(\|\rho\|_{L^2}+\|\rho\nabla c\|_{L^2})\|\widetilde{\Gamma}\|_{L^2}&\le C(1+\|\rho\nabla c\|_{L^2})\big((\|\nabla\widetilde{\Gamma}\|_{L^2}^\frac{1}{2}+\|\nabla\rho\|_{L^2}^\frac{1}{2}+1)\|\nabla u\|_{L^2}^\frac{1}{2}+1\big)\\
    &\le \frac{1}{8}\|\nabla\widetilde\Gamma\|_{L^2}^2+C\|\rho\nabla c\|_{L^2}^2+C\|\nabla\rho\|_{L^2}^2+C\|\nabla u\|_{L^2}^2+C.
\end{aligned}
\]
To estimate the convection term, we use H\"older's inequality,
the Sobolev embedding, the Gagliardo--Nirenberg inequality,
\eqref{eq1_t1lem_energy}, and \eqref{ineq1_lem_Gamma2},
followed by Young's inequality, to obtain
\[
-\frac{1}{2}\int_{\R^3} u\cdot\nabla(\partial_z\phi)\rho\widetilde{\Gamma} dx
\le \frac{1}{4}\|\nabla\widetilde\Gamma\|_{L^2}^2
+C\|\nabla\rho\|_{L^2}^2+C\|\nabla u\|_{L^2}^2+C.
\]
Summing up the above estimates, we arrive at 
\begin{equation}\label{ineq_lem_Gamma2}
\begin{aligned}
\frac{d}{dt}\|\widetilde{\Gamma}\|_{L^2}^2+\|\nabla\widetilde{\Gamma}\|_{L^2}^2 \le C(\|\rho\nabla c\|_{L^2}^2+\|\nabla\rho\|_{L^2}^2+\|\nabla u\|_{L^2}^2+1).
\end{aligned}
\end{equation}
Integrating \eqref{ineq_lem_Gamma2}  over $(0, t)$, and employing \eqref{eq1_t1lem_energy} and \eqref{eq2_t1lem_energy}, we have
$$ \|\widetilde{\Gamma}(\cdot,t)\|_{L^2}^2+\int_0^t\|\nabla\widetilde{\Gamma}(\cdot,s)\|_{L^2}^2 ds \le C(1+t)^2. $$
Recalling the definition $\widetilde{\Gamma}=\Gamma-\frac{1}{2}\rho\partial_z\phi$, the $L^2$-boundedness for $\rho$ in \eqref{eq1_t1lem_energy} together with the condition \eqref{cond_phi} implies \eqref{eq1_lem_Gamma2}.
\end{proof}

\begin{lemma}\label{lem_u_L6}
There exists $C>0$ such that, for all $t\in(0,T_{\max})$,
\begin{equation}\label{eq1_lem1-9}
\|u(\cdot,t)\|_{L^6}\le C(1+t)^\frac{5}{3}.
\end{equation}
\end{lemma}

\begin{proof}
Recall the identities relating $\omega$ and its component $\omega_\theta$:
\begin{equation}\label{eq2_lem1-9}
\|\omega\|_{L^2}=\|\omega_\theta\|_{L^2}\quad\text{ and }\quad\|\nabla\omega\|_{L^2}^2=\|\nabla\omega_\theta\|_{L^2}^2+\|\frac{\omega_\theta}{r}\|_{L^2}^2.
\end{equation}
Testing the equation for $\omega_\theta$ in \eqref{eq_omega} against $\omega_\theta$, and using the identities above, together with H\"older's inequality, we obtain
\[
\begin{aligned}
\frac{1}{2}&\frac{d}{dt}\|\omega\|_{L^2}^2+\|\nabla\omega\|_{L^2}^2\le\|\frac{u^r}{r}\|_{L^6}\|\omega_\theta\|_{L^\frac{12}{5}}^2+2\|\nabla\rho\|_{L^2}\|\nabla\phi\|_{L^\infty}\|\omega_\theta\|_{L^2}.
\end{aligned}
\]
By the axisymmetric estimate in \cite[Eq.~(30)]{hmidi2010Globalwellposedness}, we have
\begin{equation}\label{eq2a_lem1-9}
\|\frac{u^r}{r}(\cdot,t)\|_{L^6}\le C\|\Gamma(\cdot,t)\|_{L^2}.
\end{equation}
With this, the Gagliardo--Nirenberg inequality and Young's inequality yield
\begin{equation}\label{eq3_lem1-9}
\begin{aligned}
\|\frac{u^r}{r}\|_{L^6}\|\omega_\theta\|_{L^\frac{12}{5}}^2&\le \frac{1}{2}\|\nabla\omega_\theta\|_{L^2}^2+C\|\Gamma\|_{L^2}^\frac{4}{3}\|\omega_\theta\|_{L^2}^2.
\end{aligned}
\end{equation}
Combining the above estimates and using \eqref{eq2_lem1-9} and Young's inequality, we attain
\begin{equation}\label{eq4_lem1-9}
\begin{aligned}
\frac{d}{dt}\|\omega\|_{L^2}^2+\|\nabla\omega\|_{L^2}^2&\le C\|\Gamma\|_{L^2}^\frac{4}{3}\|\omega\|_{L^2}^2+C\|\nabla\rho\|_{L^2}\|\omega\|_{L^2}.
\end{aligned}
\end{equation}
Integrating this over time in accordance with \eqref{eq1_t1lem_energy} and \eqref{eq1_lem_Gamma2}, together with Young's inequality, yields
\[
\begin{aligned}
\|\omega(\cdot,t)\|_{L^2}^2+\int_0^t \|\nabla\omega\|_{L^2}^2 ds
&\le C(1+t)^\frac{4}{3}\int_0^t\|\omega\|_{L^2}^2 ds+C.
\end{aligned}
\]
Recall that $\|\omega\|_{L^2}=\|\nabla u\|_{L^2}$. By \eqref{eq2_t1lem_energy},
 we thus deduce
$
\|\nabla u(\cdot,t)\|_{L^2}^2\le C(1+t)^\frac{10}{3}.
$
Hence, we get \eqref{eq1_lem1-9} via the Sobolev embedding $\dot{H}^1\hookrightarrow L^6$.
\end{proof}

We are now in a position to complete the proof of our first theorem.

\subsection*{Proof of Theorem~\ref{THM1}}
Suppose for contradiction that $T_{\max}<\infty$. Then, the estimates obtained for $\rho$ and $u$ in Lemma~\ref{t1lem_energy} and Lemma~\ref{lem_u_L6}  are sufficient to guarantee that \eqref{blowup} fails. 
Consequently, we must have $T_{\max}=\infty$.\qed

\section{Temporal decay: Proof of Theorem~\ref{THM2}}

Let \((\rho,c,u)\) denote the global regular solution from Theorem~\ref{THM1}. The additional $L^1$-assumption \eqref{assume_L1} leads to mass conservation and dissipation for $\rho$ and $c$, respectively: 
\begin{alignat}{2}
\|\rho(\cdot,t)\|_{L^1}
&=\|\rho_0\|_{L^1}(=M),
&\qquad& \text{for all } t>0,
\label{eq1_sec3}
\\
\|c(\cdot,t)\|_{L^1}
&\le \|c_0\|_{L^1},
&\qquad& \text{for all } t>0.
\label{eq2_sec3}
\end{alignat}
These properties allow us to upgrade the energy bounds from the previous section to algebraic decay estimates.

\subsection{Decay estimates}

We first derive decay estimates for $\rho$. To this end, we combine the weighted $L^2$-estimate in Lemma~\ref{lem_L2} with the $L^1$-control.
The resulting decay weakens the forcing term $\rho\nabla\phi$ and improves the energy bounds for $u$. This yields the following estimates, improving those obtained in Lemma~\ref{t1lem_energy}.

\begin{lemma}\label{t2lem_decays}
 There exists $C>0$ such that, for all $t>0$,
\begin{gather}
\|\rho(\cdot,t)\|_{L^p}\le C(1+t)^{-\frac{3}{2}(1-\frac{1}{p})},\quad 1\le p\le 2,\label{eq1_t2lem_decays}\\
\|u(\cdot,t)\|_{L^2}^2+
\int_0^t\|\nabla u(\cdot,s)\|_{L^2}^2 ds
\le C(1+t)^\frac{1}{2}.\label{eq2_t2lem_decays}
\end{gather}
\end{lemma}

\begin{proof}
To exploit \eqref{eq3_lem1-2}, we observe that
\[
\begin{aligned}
\int_{\R^3}|\nabla(\rho\sqrt{\varphi(c)})|^2 dx &\le 2\int_{\R^3}\varphi(c)|\nabla\rho|^2 dx+\int_{\R^3}\frac{(\varphi'(c))^2}{\varphi(c)}\rho^2|\nabla c|^2 dx\\
&\le 2\int_{\R^3}\varphi(c)|\nabla\rho|^2 dx+C\int_{\R^3}\rho^2|\nabla c|^2 dx,
\end{aligned}
\]
due to the boundedness of $\varphi'$ and $\varphi\ge 1$ on $[0,\gamma]$.
Moreover, invoking the Gagliardo--Nirenberg inequality, we have
\[
\begin{aligned}
\|\rho\sqrt{\varphi(c)}\|_{L^2}\le C\|\nabla(\rho\sqrt{\varphi(c)})\|_{L^2}^\frac{3}{5}\|\rho\sqrt{\varphi(c)}\|_{L^1}^\frac{2}{5}\le C \|\varphi\|_{L^\infty(0,\gamma)}^\frac{1}{5}\|\rho_0\|_{L^1}^\frac{2}{5}\|\nabla(\rho\sqrt{\varphi(c)})\|_{L^2}^\frac{3}{5},
\end{aligned}
\]
where we used \eqref{eq1_sec3}. Similarly, 
$
\|c\|_{L^2}\le C\|\nabla c\|_{L^2}^{3/5}\|c\|_{L^1}^{2/5}\le C\|c_0\|_{L^1}^{2/5}\|\nabla c\|_{L^2}^{3/5}.
$
Writing
$y(t):=\int_{\R^3}\rho^2\varphi(c)dx+K\int_{\R^3}c^2dx$,
we thus obtain
\[
\|\nabla(\rho\sqrt{\varphi(c)})\|_{L^2}^2
+\|\nabla c\|_{L^2}^2
\ge
C\left(
\|\rho\sqrt{\varphi(c)}\|_{L^2}^\frac{10}{3}
+\|c\|_{L^2}^\frac{10}{3}
\right)
\ge
C y^\frac{5}{3}.
\]
Combining the above estimates, it follows from \eqref{eq3_lem1-2} that
$
y'(t)+C y^\frac{5}{3}(t)\le 0.
$
Integrating this over time provides 
\[
\|\rho(\cdot,t)\|_{L^2}^2\le\|\rho\sqrt{\varphi(c)}(\cdot,t)\|_{L^2}^2\le y(t)\le C(1+t)^{-\frac{3}{2}}.
\]
Interpolating between $L^1$ and $L^2$ yields the asserted estimate for $\rho$. Moreover, the energy identity for $u$ in \eqref{eq3_lem_u_L2} gives
$
\frac{d}{dt}\|u(\cdot,t)\|_{L^2}
\le C\|\rho(t)\|_{L^2}
\le C(1+t)^{-\frac{3}{4}},
$
and hence $\|u(\cdot,t)\|_{L^2}\le C(1+t)^{1/4}$. Integrating \eqref{eq3_lem_u_L2} once more gives
\[
\int_0^t\|\nabla u(s)\|_{L^2}^2 ds
\le C(1+t)^\frac{1}{2}.
\]
\end{proof}

 Using the divergence-free condition, the uniform decay of $c$ can be obtained via a Moser-type iteration, independently of $u$.

 \begin{lemma}\label{lem1-4}
There exists $C>0$ such that, for all $t>0$,
\begin{equation}\label{eq1_lem2-2n}
\|c(\cdot,t)\|_{L^q}\le C(1+t)^{-\frac{3}{2}\left(1-\frac{1}{q}\right)},\quad 1\le q\le\infty.
\end{equation}
\end{lemma}

\begin{proof}
Let $q_k=2^k$ for $k\ge0$, and define
$
M_k:=\sup_{t>0}(1+t)^{\frac{3}{2}(1-\frac{1}{q_k})}\|c(\cdot,t)\|_{L^{q_k}}.
$
For $k\ge 1$, testing the equation for $c$ by $q_kc^{q_k-1}$ and using the Gagliardo--Nirenberg inequality yields
\[
y_k'
+
C\frac{q_k-1}{q_k}
M_{k-1}^{-\frac{2}{3}q_k}
(1+t)^{q_k-2}y_k^\frac{5}{3}
\le0,
\qquad
y_k:=\|c\|_{L^{q_k}}^{q_k}.
\]
Dividing by $y_k^\frac{5}{3}(t)$, integrating over $(0,t)$, and multiplying by $(1+t)^{-(q_k-1)}$, we obtain
\[
\begin{aligned}
(1+t)^{-(q_k-1)}y_k^{-\frac{2}{3}}(t) &\ge (1+t)^{-(q_k-1)}y_k^{-\frac{2}{3}}(0)+\big( 1-(1+t)^{-(q_k-1)} \big)\frac{2C}{3q_k} M_{k-1}^{-\frac{2}{3}q_k}\\
&\ge \min \Big\{ y_k^{-\frac{2}{3}}(0), \frac{2C}{3q_k} M_{k-1}^{-\frac{2}{3}q_k} \Big\}.
\end{aligned}
\]
We thus deduce that for all $t>0$,
$
M_k
\le
\max\big\{
\|c_0\|_{L^{q_k}},
C^\frac{1}{q_k}q_k^\frac{3}{2q_k}M_{k-1}
\big\}.
$
Since $\sup_k\|c_0\|_{L^{q_k}}\le \|c_0\|_{L^1}+\|c_0\|_{L^\infty}$ and 
$\prod_{k=1}^\infty C^{1/q_k}q_k^{3/(2q_k)}<\infty,$
we obtain $\sup_kM_k<\infty$. Letting $k\to\infty$ proves
$
\|c(\cdot,t)\|_{L^\infty}\le C(1+t)^{-\frac{3}{2}},
$
and interpolation with \eqref{eq2_sec3} yields the claim for all $1\le q\le\infty$.
\end{proof}

\begin{remark}
We remark that the decay result for $c$ can also be established in the $L^2$ setting of Section~\ref{sec3}. More precisely, by adapting the same approach based on energy estimates and the Gagliardo--Nirenberg inequality, we can prove the decay bound
$\|c(\cdot,t)\|_{L^q} \lesssim (1+t)^{-\frac{3}{2}\left(\frac{1}{2}-\frac{1}{q}\right)}$ for $2\le q \le \infty$.
\end{remark}

The decay of $c$ allows us to derive corresponding estimates for its gradient.

\begin{lemma}\label{lem1-6}
There exists $C>0$ such that, for all $t>0$,
\begin{gather}
\|\nabla c(\cdot,t)\|_{L^2}\le C(1+t)^{-\frac{5}{4}},\label{eq4_lem2-2n}\\
\int_0^t(1+s)^3\|\Delta c(\cdot,s)\|_{L^2}^2 ds\le C(1+t)^\frac{1}{2}.\label{eq5_lem2-2n}
\end{gather}
\end{lemma}

\begin{proof}
Testing the $c$-equation by $-\Delta c$, integrating by parts, and using $\nabla\cdot u=0$, we obtain
\[
\frac{1}{2}\frac{d}{dt}\|\nabla c\|_{L^2}^2+\|\Delta c\|_{L^2}^2
\le
\|\nabla u\|_{L^2}\|\nabla c\|_{L^4}^2
+\|\rho\|_{L^2}\|c\|_{L^\infty}\|\Delta c\|_{L^2}.
\]
Since $
\|\nabla c\|_{L^4}^2
\le C\|\Delta c\|_{L^2}\|c\|_{L^\infty}$ by the Gagliardo--Nirenberg inequality,
Young's inequality gives
\begin{equation}\label{eq6_lem2-2n}
\frac{d}{dt}\|\nabla c\|_{L^2}^2+\|\Delta c\|_{L^2}^2
\le
C\|c\|_{L^\infty}^2
\big(\|\nabla u\|_{L^2}^2+\|\rho\|_{L^2}^2\big).
\end{equation}
Using integration by parts, \eqref{eq1_lem2-2n}, and Young's inequality, 
\[
3(1+t)^2\|\nabla c\|_{L^2}^2
\le
\frac{1}{2}(1+t)^3\|\Delta c\|_{L^2}^2
+C(1+t)^{-\frac{1}{2}}.
\]
Multiplying \eqref{eq6_lem2-2n} by $(1+t)^3$ and using
\eqref{eq1_t2lem_decays} and \eqref{eq1_lem2-2n}, we obtain
\[
\frac{d}{dt}\left[(1+t)^3\|\nabla c\|_{L^2}^2\right]
+\frac{1}{2}(1+t)^3\|\Delta c\|_{L^2}^2
\le
C\|\nabla u\|_{L^2}^2+C(1+t)^{-\frac{1}{2}}.
\]
Integrating in time and using \eqref{eq2_t2lem_decays}, we get the desired estimates.
\end{proof}

\subsection{Uniform decay of the density}

To derive the $L^\infty$-decay of $\rho$, we first improve the vorticity bounds obtained in the previous section and then establish decay of $\nabla c$ in $L^4$. These estimates allow us to close a Moser iteration for $\rho$.
\begin{lemma}\label{t2lem_Gamma_L2}
There exists $C>0$ such that, for all $t>0$,
\[
\|\Gamma(\cdot,t)\|_{L^2}\le C,
\qquad
\|\omega(\cdot,t)\|_{L^2}\le C(1+t)^\frac{1}{4}.
\]
\end{lemma}

\begin{proof}
We start from \eqref{eq2_lem_Gamma2}. As in the proof of Lemma~\ref{lem_Gamma2}, 
integration by parts and H\"older's inequality yield
\[
\begin{aligned}
    \frac{d}{dt}\|\widetilde{\Gamma}\|_{L^2}^2+2\|\nabla\widetilde{\Gamma}\|_{L^2}^2 &\le C\|\rho\|_{L^2}\|\widetilde{\Gamma}\|_{L^2}+C\|\rho\|_{L^2}\|\nabla\widetilde{\Gamma}\|_{L^2}+C\|\rho\|_{L^3}\|\nabla c\|_{L^2}\|\widetilde{\Gamma}\|_{L^6}\\
    &\quad+C\|\rho\nabla c\|_{L^2}\|\nabla\widetilde{\Gamma}\|_{L^2}+C\|u\|_{L^3}\|\rho\|_{L^2}\|\widetilde{\Gamma}\|_{L^6}\\
 &=:I_1+I_2+I_3+I_4+I_5.
\end{aligned}
\]
Using \eqref{ineq1_lem_Gamma2}, the Gagliardo--Nirenberg and
Young inequalities, and $\|\omega\|_{L^2}=\|\nabla u\|_{L^2}$,
we estimate the five terms by
\begin{gather*}
I_1\le\frac14\|\nabla\widetilde\Gamma\|_{L^2}^2
+C\|\nabla\rho\|_{L^2}^2
+C(1+t)^{-1}\|\nabla u\|_{L^2}^{\frac23}
+C(1+t)^{-\frac98}\|\nabla u\|_{L^2}^{\frac12}
+C(1+t)^{-\frac32},\\
I_2+I_4\le\frac14\|\nabla\widetilde\Gamma\|_{L^2}^2
+C\|\rho\nabla c\|_{L^2}^2+C(1+t)^{-\frac32},\\
I_3+I_5\le\frac14\|\nabla\widetilde\Gamma\|_{L^2}^2
+C\|\nabla\rho\|_{L^2}^2
+C(1+t)^{-\frac54}\|\nabla u\|_{L^2}
+C(1+t)^{-\frac32},
\end{gather*}
where we used Lemma~\ref{t2lem_decays} and \eqref{eq4_lem2-2n}.
Combining the above estimates, we obtain
\begin{equation}\label{t2eq2_Gamma_L2}
\begin{aligned}
\frac{d}{dt}\|\widetilde{\Gamma}\|_{L^2}^2
&+\|\nabla\widetilde{\Gamma}\|_{L^2}^2
\le C\big(
\|\nabla\rho\|_{L^2}^2
+\|\rho\nabla c\|_{L^2}^2
+(1+t)^{-\frac{3}{2}} \\
&\qquad+(1+t)^{-1}\|\nabla u\|_{L^2}^\frac{2}{3}
+(1+t)^{-\frac{9}{8}}\|\nabla u\|_{L^2}^\frac{1}{2}
+(1+t)^{-\frac{5}{4}}\|\nabla u\|_{L^2}
\big).
\end{aligned}
\end{equation}
Multiplying this by $(1+t)^2$ gives
\begin{equation}\label{t3eq2_Gamma_L2}
\frac{d}{dt}\big[(1+t)^2\|\widetilde{\Gamma}\|_{L^2}^2\big]+(1+t)^2\|\nabla\widetilde{\Gamma}\|_{L^2}^2 \le 2(1+t)\|\widetilde{\Gamma}\|_{L^2}^2+(1+t)^2 R(t),
\end{equation}
where $R(t)$ represents the right-hand side of \eqref{t2eq2_Gamma_L2}. Using \eqref{ineq1_lem_Gamma2} and Young's inequality, together with the relation $\|\omega\|_{L^2}=\|\nabla u\|_{L^2}$, we obtain
\[
\begin{aligned}
2(1+t)\|\widetilde{\Gamma}\|_{L^2}^2 &\le C(1+t)\big( \|\nabla\widetilde{\Gamma}\|_{L^2}+\|\nabla\rho\|_{L^2}+\|\rho\|_{L^2} \big)\|\nabla u\|_{L^2}+C(1+t)\|\rho\|_{L^2}^2 \\
&\le \frac{1}{2}(1+t)^2\|\nabla\widetilde{\Gamma}\|_{L^2}^2+C(1+t)^2\|\nabla\rho\|_{L^2}^2+C\|\nabla u\|_{L^2}^2+C(1+t)^\frac{1}{2}.
\end{aligned}
\]
By H\"older's inequality, \eqref{eq1_t1lem_energy}, and \eqref{eq2_t2lem_decays}, we can deduce
$\int_0^t(1+s)^2R(s)ds \le C(1+t)^2$.
This, upon integration of \eqref{t3eq2_Gamma_L2} over time, leads to
\[
(1+t)^2\|\widetilde{\Gamma}(\cdot,t)\|_{L^2}^2+\frac{1}{2}\int_0^t (1+s)^2\|\nabla\widetilde{\Gamma}(\cdot,s)\|_{L^2}^2 ds \le C(1+t)^2.
\]
The relation $\widetilde{\Gamma}=\Gamma-\frac{1}{2}\rho\partial_z\phi$ together with \eqref{eq1_t2lem_decays} yields $\|\Gamma(\cdot,t)\|_{L^2}\le C$.

We conclude the proof by using the integration of \eqref{eq4_lem1-9} over time:
\[
\|\omega(\cdot,t)\|_{L^2}^2\le\|\omega_0\|_{L^2}^2+\int_0^t\|\nabla\rho\|_{L^2}^2ds+C\int_0^t\|\nabla u\|_{L^2}^2 ds\le C(1+t)^\frac{1}{2},
\]
where we used the $L^2$-bound of $\Gamma$, \eqref{eq1_t1lem_energy}, and \eqref{eq2_t2lem_decays}.
\end{proof}

\begin{lemma}\label{t2lem_nablac_L4}
There exists $C>0$ such that, for all $t>0$,
\begin{equation}\label{t2eq1_nablac_L4}
\|\nabla c(\cdot,t)\|_{L^4}\le C(1+t)^{-\frac{3}{4}}.
\end{equation}
\end{lemma}

\begin{proof}
Testing the equation for $c$ by
$-\nabla\cdot(|\nabla c|^2\nabla c)$, integrating by parts, and using the pointwise identity $\nabla c\cdot\nabla\Delta c=\frac{1}{2}\Delta |\nabla c|^2-|\nabla^2 c|^2$ and 
$\nabla\cdot u=0$, we obtain
\[
\frac{d}{dt}\|\nabla c\|_{L^4}^4
+\|\nabla|\nabla c|^2\|_{L^2}^2
+\int_{\R^3}|\nabla c|^2|\nabla^2c|^2 dx
\le
C\|\nabla u\|_{L^2}^4\|\nabla c\|_{L^4}^4
+C\|c\|_{L^\infty}^2\|\rho\nabla c\|_{L^2}^2.
\]
Since
$
\|\nabla c\|_{L^4}^4
\le C\|\Delta c\|_{L^2}^2\|c\|_{L^\infty}^2
$ by the Gagliardo--Nirenberg inequality,
the decay estimates in Lemma~\ref{lem1-4} and Lemma~\ref{t2lem_Gamma_L2} with $\|\omega\|_{L^2}=\|\nabla u\|_{L^2}$ imply
\[
\frac{d}{dt}\|\nabla c\|_{L^4}^4
\le
C(1+t)^{-2}\|\Delta c\|_{L^2}^2
+C(1+t)^{-3}\|\rho\nabla c\|_{L^2}^2.
\]
Multiplying by $(1+t)^5$ and using again
$\|\nabla c\|_{L^4}^4
\le C\|\Delta c\|_{L^2}^2\|c\|_{L^\infty}^2$, we obtain
\[
\frac{d}{dt}\left[(1+t)^5\|\nabla c\|_{L^4}^4\right]
\le
C(1+t)^3\|\Delta c\|_{L^2}^2
+C(1+t)^2\|\rho\nabla c\|_{L^2}^2.
\]
Thanks to \eqref{eq1_t1lem_energy} and \eqref{eq5_lem2-2n}, integration yields
$
(1+t)^5\|\nabla c(\cdot,t)\|_{L^4}^4\le C(1+t)^2,
$
as desired.
\end{proof}

The $L^4$-decay of $\nabla c$ weakens the chemotactic effect, allowing us to close the Moser iteration and obtain the uniform decay of $\rho$.

\begin{lemma}\label{lem_rho_Linfty}
There exists $C>0$ such that, for all $t>0$,
\begin{equation}\label{eq1_lem_rho_Linfty}
   \|\rho(\cdot, t)\|_{L^p}\le C (1+t)^{-\frac{3}{2}(1-\frac{1}{p})},\quad 1\le p\le\infty.
\end{equation}
\end{lemma}

\begin{proof}
Fix $T>0$, set $p_k=2^{k+1}$ for $k\ge0$, and define
\[
    M_k(T):=\sup_{0\le t\le T}\Big( (1+t)^{\frac{3}{2}\left(1-\frac{1}{p_k}\right)}\|\rho(\cdot, t)\|_{L^{p_k}}\Big).
\]
For $k\ge1$, testing the equation for $\rho$ by $p_k\rho^{p_k-1}$ and using H\"older's and Young's inequalities together with \eqref{t2eq1_nablac_L4}, we obtain 
\[
\frac{d}{dt}\|\rho\|_{L^{p_k}}^{p_k}
+\|\nabla\rho^{p_k/2}\|_{L^2}^2
\le
Cp_k^8(1+t)^{-6}\|\rho\|_{L^{p_k}}^{p_k}.
\]
Indeed,
\[
\begin{aligned}
Cp_k^2\int_{\R^3}\rho^{p_k}|\nabla c|^2 dx
&\le
Cp_k^2
\|\rho^{p_k/2}\|_{L^4}^2
\|\nabla c\|_{L^4}^2\\
&\le
Cp_k^2
\|\nabla\rho^{p_k/2}\|_{L^2}^\frac{3}{2}
\|\rho^{p_k/2}\|_{L^2}^\frac{1}{2}
\|\nabla c\|_{L^4}^2\\
&\le
\frac{1}{2}\|\nabla\rho^{p_k/2}\|_{L^2}^2
+Cp_k^8\|\nabla c\|_{L^4}^8
\|\rho\|_{L^{p_k}}^{p_k}.
\end{aligned}
\]
By the Gagliardo--Nirenberg inequality, we have
$
\|\nabla\rho^{p_k/2}\|_{L^2}^2
\ge
C\|\rho\|_{L^{p_k}}^{5p_k/3}
\|\rho\|_{L^{p_{k-1}}}^{-2p_k/3}.
$
Set $z_k(t):=(1+t)^{\frac{3}{2}(p_k-1)}\|\rho(\cdot, t)\|_{L^{p_k}}^{p_k}$. Since $2p_{k-1}=p_k$, differentiating \(z_k\) and using the estimates above together with the definition of \(M_{k-1}(T)\), we obtain
\[
\begin{aligned}
    z_k' &=\frac{3}{2}(p_k-1)(1+t)^{-1} z_k+(1+t)^{\frac{3}{2}(p_k-1)}\frac{d}{dt}\|\rho(\cdot,t)\|_{L^{p_k}}^{p_k}\\
&\le C p_k^8(1+t)^{-1} z_k-C(M_{k-1}(T))^{-\frac{2}{3} p_k}(1+t)^{-1}z_k^\frac{5}{3}.
\end{aligned}
\]
The right-hand side is nonpositive whenever
$z_k\ge Cp_k^{12}M_{k-1}(T)^{p_k}$, with $C$ independent
of $k$ and $T$.
comparison principle therefore gives
\begin{equation}\label{eq:recurrence}
    M_k(T)\le \max \big\{\|\rho_0\|_{L^{p_k}}, \; C_2^\frac{1}{p_k} p_k^\frac{12}{p_k} M_{k-1}(T) \big\}.
\end{equation}
We may assume that $C_2\ge 1$. Note that, by interpolation, 
$\|\rho_0\|_{L^{p_k}}\le\|\rho_0\|_{L^1}+\|\rho_0\|_{L^\infty}=:K$.
Iterating \eqref{eq:recurrence} provides
\begin{equation*}
    M_k(T)\le \max\big\{K, M_0(T) \big\}\prod_{j=1}^k C_2^\frac{1}{p_j} p_j^\frac{12}{p_j}.
\end{equation*}
Since $\prod_{j=1}^\infty C^{1/p_j}p_j^{12/p_j}<\infty$ and $M_0(T)$ is bounded uniformly in $T$ by  \eqref{eq1_t2lem_decays}, the recurrence yields $\sup_k M_k(T)\le C$, with $C$ independent of $T$.
Letting $k\to\infty$ and using that $T>0$ is arbitrary gives
$
\|\rho(t)\|_{L^\infty}\le C(1+t)^{-\frac{3}{2}}$ for $t>0$.
Interpolation with the conserved $L^1$-mass \eqref{eq1_sec3} completes the proof.
\end{proof}

\subsection{Vorticity decay}

We next refine the vorticity estimates to obtain the $L^\infty$-decay of $u$. We first derive a weighted \(H^1\)-estimate for \(\rho\), which controls the forcing in the equation for \(\Gamma\).
\begin{lemma}\label{t4lem1}
 There exists $C>0$ such that, for all $t>0$,
 \begin{gather}
\|\nabla\rho(\cdot,t)\|_{L^2}\le C(1+t)^{-\frac{5}{4}},\label{t4lem1_eq1}\\
\int_0^t (1+s)^3\|\Delta\rho(\cdot,s)\|_{L^2}^2 ds\le C(1+t)^\frac{1}{2}.\label{t4lem1_eq2}
\end{gather}
\end{lemma}

\begin{proof}
Testing the equation for $\rho$  against $-\Delta\rho$ and using Young's inequality gives
\[
\frac{d}{dt}\|\nabla\rho\|_{L^2}^2+\frac{3}{2}\|\Delta\rho\|_{L^2}^2\le C\|\nabla u\|_{L^2}^2\|\rho\|_{L^\infty}^2+4\int_{\R^3}|\nabla\cdot(\rho S \nabla c)|^2 dx.
\]
Using the boundedness of $S$ and its first derivatives,
\[
|\nabla\cdot(\rho S\nabla c)|
\le
C\Big(
(1+\rho)|\nabla\rho||\nabla c|
+\rho|\nabla c|
+\rho|\nabla c|^2
+\rho|\nabla^2c|
\Big).
\]
Using \eqref{eq1_lem_rho_Linfty}, the identity
$\|\nabla^2c\|_{L^2}=\|\Delta c\|_{L^2}$,
and the Gagliardo--Nirenberg inequality
$\|\nabla f\|_{L^4}^2
\le C\|f\|_{L^\infty}\|\Delta f\|_{L^2}$,
we obtain
\[
\|\nabla\cdot(\rho S\nabla c)\|_{L^2}^2
\le
\frac{1}{8}\|\Delta\rho\|_{L^2}^2
+C\|\rho\|_{L^\infty}^2
\big(
\|\nabla c\|_{L^2}^2+\|\Delta c\|_{L^2}^2
\big).
\]
We thus deduce
\begin{equation}\label{t4lem1_eq2n}
\begin{aligned}
\frac{d}{dt}\|\nabla\rho\|_{L^2}^2+\|\Delta\rho\|_{L^2}^2\le C\|\rho\|_{L^\infty}^2\big(\|\nabla u\|_{L^2}^2+\|\nabla c\|_{L^2}^2+\|\Delta c\|_{L^2}^2\big).
\end{aligned}
\end{equation}
Using integration by parts, \eqref{eq1_t2lem_decays}, and Young's inequality,
\[
3(1+t)^2\|\nabla\rho\|_{L^2}^2
\le C(1+t)^\frac{5}{4}\|\Delta\rho\|_{L^2}
\le \frac{1}{2}(1+t)^3\|\Delta\rho\|_{L^2}^2
+C(1+t)^{-\frac{1}{2}}.
\]
Multiplying \eqref{t4lem1_eq2n} by $(1+t)^3$ and using again \eqref{eq1_lem_rho_Linfty}, we thus obtain
\begin{equation}\label{t4lem1_eq3}
\frac{d}{dt}\left[(1+t)^3\|\nabla\rho\|_{L^2}^2\right]
+\frac{1}{2}(1+t)^3\|\Delta\rho\|_{L^2}^2
\le
C\Big(
\|\nabla u\|_{L^2}^2+\|\nabla c\|_{L^2}^2+\|\Delta c\|_{L^2}^2
\Big)
+C(1+t)^{-\frac{1}{2}}.
\end{equation}
Integrating \eqref{t4lem1_eq3} in time and using \eqref{eq2_t2lem_decays}, \eqref{eq4_lem2-2n}, and \eqref{eq5_lem2-2n}, we obtain both assertions.
\end{proof}

The decay of $\nabla\rho$ allows us to control the singular forcing
term in the equation for $\Gamma$ and thereby improve the vorticity bounds
obtained in Lemma~\ref{t2lem_Gamma_L2}.

 Before proceeding with the estimates, we state an inequality for axisymmetric functions. Recalling the cylindrical Laplacian $\Delta\rho=\partial_r^2\rho+\frac{1}{r}\partial_r\rho+\partial_z^2\rho$ and applying integration by parts, we deduce
\[
\begin{aligned}
\int_{\R^3}|\Delta\rho|^2 dx &=2\pi\int_{-\infty}^\infty\int_0^\infty \Big( \partial_r^2\rho+\frac{1}{r}\partial_r\rho+\partial_z^2\rho \Big)^2 r dr dz \\
&=\int_{\R^3}\Big( |\partial_r^2\rho|^2+\frac{1}{r^2}|\partial_r\rho|^2+|\partial_z^2\rho|^2+2|\partial_r \partial_z\rho|^2 \Big)dx,
\end{aligned}
\]
which immediately yields
\begin{equation}\label{eqn_Drho}
\|\frac{1}{r}\partial_r\rho\|_{L^2}\le\|\Delta\rho\|_{L^2}.
\end{equation}

\begin{lemma}\label{t4lem_vorticity_decay}
There exists $C>0$ such that, for all $t>0$,
\begin{equation}\label{eq1_t4lem_vorticity_decay}
\|\Gamma(\cdot,t)\|_{L^2}\le C(1+t)^{-\frac{1}{2}},
\qquad
\|\omega(\cdot,t)\|_{L^2}\le C(1+t)^{-\frac{1}{12}}.
\end{equation}
\end{lemma}
\begin{proof}
Testing \eqref{eq_Gamma} against $\Gamma$ yields
\begin{equation}\label{t2lem_G_eq1}
\begin{aligned}
\frac{1}{2}\frac{d}{dt}\|\Gamma\|_{L^2}^2+\|\nabla\Gamma\|_{L^2}^2\le\int_{\R^3} \partial_z\rho\frac{\partial_r\phi}{r}\Gamma dx-\int_{\R^3} \frac{\partial_r\rho}{r}\partial_z\phi\Gamma dx.
\end{aligned}
\end{equation}
By means of H\"older's inequality and \eqref{eqn_Drho}, we have
\[
\int_{\R^3} \partial_z\rho\frac{\partial_r\phi}{r}\Gamma dx-\int_{\R^3} \frac{\partial_r\rho}{r}\partial_z\phi\Gamma dx\le C\|\nabla\rho\|_{L^2}\|\Gamma\|_{L^2}+C\|\Delta\rho\|_{L^2}\|\Gamma\|_{L^2}.
\]
By \eqref{ineq_Gamma_u} along with \eqref{eq2_t2lem_decays}, we have
$
\|\Gamma\|_{L^2}^3 \le C(1+t)^\frac{1}{4}\|\nabla\Gamma\|_{L^2}^2.
$
Substituting these estimates into \eqref{t2lem_G_eq1}, dividing by $\|\Gamma\|_{L^2}$, and writing $y(t):=\|\Gamma(\cdot,t)\|_{L^2}$, we obtain
\[
y'+C_0(1+t)^{-\frac{1}{4}}y^2\le C_1(1+t)^{-\frac{5}{4}}+C\|\Delta\rho\|_{L^2},
\]
where we used \eqref{t4lem1_eq1}. 
Choose $K\ge y(0)$ so large that
$C_0K^2-K/2\ge C_1$ and $2C_0K\ge1$.
Then $y_1(t):=K(1+t)^{-\frac12}$ satisfies
\[
y_1'+C_0(1+t)^{-\frac14}y_1^2
\ge C_1(1+t)^{-\frac54}.
\]
Since $y^2-y_1^2\ge2y_1(y-y_1)$ on $\{y>y_1\}$,
the function $y_2:=(y-y_1)_+$ satisfies
\[
y_2'+(1+t)^{-\frac34}y_2
\le C\|\Delta\rho\|_{L^2},
\qquad y_2(0)=0.
\]
Multiplying this by $(1+t)^\frac{3}{4}$, integrating over $(0,t)$,
and applying H\"older's inequality and \eqref{t4lem1_eq2}, we get
\[
(1+t)^{\frac34}y_2(t)
\le C\int_0^t(1+s)^{\frac34}
\|\Delta\rho(\cdot,s)\|_{L^2}\,ds
\le C(1+t)^{\frac14}.
\]
Thus $y\le y_1+y_2\le C(1+t)^{-\frac12}$.

For $\omega$, the Gagliardo--Nirenberg inequality and
\eqref{eq2_t2lem_decays} give
$\|\nabla\omega\|_{L^2}^2
\ge C_0(1+t)^{-\frac12}\|\omega\|_{L^2}^4$.
Using this bound, the decay of $\Gamma$, and \eqref{t4lem1_eq1}
in \eqref{eq4_lem1-9}, and applying Young's inequality, we obtain
\[
\frac{d}{dt}\|\omega\|_{L^2}^2
+\frac{C_0}{2}(1+t)^{-\frac12}\|\omega\|_{L^2}^4
\le C(1+t)^{-\frac56}+C(1+t)^{-\frac32}
\le C(1+t)^{-\frac56}.
\]
Lemma~\ref{lem_ODI}, applied to
$y(t):=\|\omega(\cdot,t)\|_{L^2}^2$,
now gives \eqref{eq1_t4lem_vorticity_decay}.
\end{proof}

To obtain the $L^\infty$-decay of $u$, we next improve the vorticity estimate to $L^4$.
\begin{lemma}\label{lem:omega_L4_decay}
There exists $C>0$ such that, for all $t>0$,
\begin{equation}\label{eq_omega_L4_decay}
\|\omega(\cdot,t)\|_{L^4}
\le
C(1+t)^{-\frac{1}{3}}.
\end{equation}
\end{lemma}

\begin{proof}
Testing \eqref{eq_omega} by $\omega_\theta^3$ gives
\begin{equation}\label{eq_omega_L4_energy}
\begin{aligned}
\frac{1}{4}\frac{d}{dt}\|\omega_\theta\|_{L^4}^4
+\frac{3}{4}&\|\nabla(\omega_\theta^2)\|_{L^2}^2
+\int_{\R^3}\frac{\omega_\theta^4}{r^2} dx=\int_{\R^3}\frac{u^r}{r}\omega_\theta^4 dx+
\int_{\R^3}
(\partial_z\rho\partial_r\phi
-\partial_r\rho\partial_z\phi)
\omega_\theta^3 dx.
\end{aligned}
\end{equation}
We first estimate the vortex-stretching term. By
\eqref{eq2a_lem1-9}, the Gagliardo--Nirenberg inequality, and Young's
inequality,
\begin{equation}\label{eq_omega_L4_stretching}
\left|
\int_{\R^3}\frac{u^r}{r}\omega_\theta^4 dx
\right|\le
C\|\Gamma\|_{L^2}
\|\nabla(\omega_\theta^2)\|_{L^2}^\frac{7}{5}
\|\omega_\theta^2\|_{L^1}^\frac{3}{5}\le
\frac{1}{6}\|\nabla(\omega_\theta^2)\|_{L^2}^2
+
C\|\Gamma\|_{L^2}^\frac{10}{3}
\|\omega\|_{L^2}^4.
\end{equation}
For the forcing term, H\"older's, Gagliardo--Nirenberg, and Young's
inequalities give
\[
\begin{aligned}
\left|
\int_{\R^3}
(\partial_z\rho\partial_r\phi
-\partial_r\rho\partial_z\phi)
\omega_\theta^3 dx
\right|
&\le
C\|\nabla\rho\|_{L^2}
\|\nabla(\omega_\theta^2)\|_{L^2}^\frac{3}{4}
\|\omega_\theta^2\|_{L^2}^\frac{3}{4}\\
&\le
\frac{1}{6}\|\nabla(\omega_\theta^2)\|_{L^2}^2
+
C\|\nabla\rho\|_{L^2}^\frac{8}{5}
\|\omega_\theta^2\|_{L^2}^\frac{6}{5}.
\end{aligned}
\]
Dropping the nonnegative third term on the left-hand side of
\eqref{eq_omega_L4_energy} and using
\eqref{eq1_t4lem_vorticity_decay} and \eqref{t4lem1_eq1}, we obtain
\begin{equation}\label{eq_omega_L4_diff}
\frac{d}{dt}\|\omega_\theta\|_{L^4}^4
+\|\nabla(\omega_\theta^2)\|_{L^2}^2
\le
C(1+t)^{-2}
+
C(1+t)^{-2}
\|\omega_\theta^2\|_{L^2}^\frac{6}{5}.
\end{equation}
On the other hand, the Gagliardo--Nirenberg inequality and
\eqref{eq1_t4lem_vorticity_decay} yield
\begin{equation}\label{eq2_omega_L4_diff}
\|\nabla(\omega_\theta^2)\|_{L^2}^2
\ge C_0(1+t)^\frac{2}{9}
\|\omega_\theta\|_{L^4}^\frac{20}{3}.
\end{equation}
Set $y(t):=\|\omega_\theta(\cdot,t)\|_{L^4}^4$. Then
\eqref{eq_omega_L4_diff}, \eqref{eq2_omega_L4_diff},
and Young's inequality imply
\[
y'+\frac{C_0}{2}(1+t)^\frac{2}{9}y^\frac{5}{3}
\le C(1+t)^{-2}.
\]
Applying Lemma~\ref{lem_ODI}, we obtain
$
y(t)\le C(1+t)^{-\frac{4}{3}},
$
which proves \eqref{eq_omega_L4_decay}.
\end{proof}

\subsection{Improved decay under a uniform gravitational field}

We now assume that $\nabla\phi=\phi_0\e_3$. In this case,
$
\widetilde\Gamma=\Gamma-\frac{\phi_0}{2}\rho,
$
and \eqref{eq2_lem_Gamma1} reduces to
\begin{equation}\label{eq_Gamma_tilde_gravity}
\partial_t\widetilde\Gamma
+u\cdot\nabla\widetilde\Gamma
-\left(\Delta+\frac{2}{r}\partial_r\right)\widetilde\Gamma
=
\frac{\phi_0}{2}\nabla\cdot(\rho S\nabla c).
\end{equation}
This cancellation allows us to improve the vorticity decay obtained above.

\begin{lemma}\label{t2lem_vorticity}
There exists $C>0$ such that, for all $t>0$,
\begin{gather}
\|\Gamma(\cdot,t)\|_{L^2}\le C(1+t)^{-\frac{3}{4}},\label{eq1_t2lem_vorticity}\\
\|\omega(\cdot,t)\|_{L^2}\le C(1+t)^{-\frac{1}{4}}.\label{eq2_t2lem_vorticity}
\end{gather}
\end{lemma}

\begin{proof}
We first prove the decay estimate for $\Gamma$. Testing
\eqref{eq_Gamma_tilde_gravity} by $\widetilde\Gamma$, and applying integration by parts and Young's inequality, 
we obtain
\[
\frac{d}{dt}\|\widetilde\Gamma\|_{L^2}^2
+\|\nabla\widetilde\Gamma\|_{L^2}^2
\le
C\|\rho\|_{L^\infty}^2\|\nabla c\|_{L^2}^2
\le C(1+t)^{-\frac{11}{2}},
\]
where we used the boundedness of $S$, \eqref{eq4_lem2-2n}, and \eqref{eq1_lem_rho_Linfty}. By \eqref{ineq_Gamma_u} and \eqref{eq2_t2lem_decays}, we have $
\|\nabla\Gamma\|_{L^2}^2\ge
C(1+t)^{-1/4}\|\Gamma\|_{L^2}^3$.
Using \eqref{eq1_t2lem_decays}, \eqref{t4lem1_eq1}, and
$\nabla\Gamma=\nabla\widetilde{\Gamma}+\frac{\phi_0}{2}\nabla\rho$,
we have
\[
\begin{aligned}
\|\nabla\widetilde{\Gamma}\|_{L^2}^2
\ge \frac12\|\nabla\Gamma\|_{L^2}^2
-C\|\nabla\rho\|_{L^2}^2\ge C(1+t)^{-\frac{1}{4}}\|\widetilde{\Gamma}\|_{L^2}^3
-C(1+t)^{-\frac{5}{2}}.
\end{aligned}
\]
Consequently,
\[
\frac{d}{dt}\|\widetilde\Gamma\|_{L^2}^2
+C(1+t)^{-\frac{1}{4}}\|\widetilde\Gamma\|_{L^2}^3
\le
C(1+t)^{-\frac{5}{2}}.
\]
Applying Lemma~\ref{lem_ODI}, we obtain
$
\|\widetilde\Gamma(\cdot,t)\|_{L^2}
\le C(1+t)^{-3/4}.
$
By \eqref{eq1_lem_rho_Linfty}, we conclude that \eqref{eq1_t2lem_vorticity} holds.

Under $\nabla\phi=\phi_0\e_3$, testing \eqref{eq_omega} by $\omega_\theta$ gives
\[
\frac{1}{2}\frac{d}{dt}\|\omega\|_{L^2}^2+\|\nabla\omega_\theta\|_{L^2}^2+\|\Gamma\|_{L^2}^2=\int_{\R^3}\frac{u^r}{r}\omega_\theta^2 dx
-\phi_0\int_{\R^3}\partial_r\rho\omega_\theta dx.
\]
Integrating by parts in $r$ and then applying Young's inequality, we obtain
\[
-\phi_0\int_{\R^3}\partial_r\rho \omega_\theta dx=\phi_0\int_{\R^3}\rho\partial_r\omega_\theta dx
+\phi_0\int_{\R^3}\rho\Gamma dx\le \frac{1}{4}\|\nabla\omega_\theta\|_{L^2}^2+\frac{1}{2}\|\Gamma\|_{L^2}^2+C\|\rho\|_{L^2}^2.
\]
By H\"older's and Young's inequalities combined with \eqref{eq3_lem1-9},
\[
\begin{aligned}
\int_{\R^3}\frac{u^r}{r}\omega_\theta^2 dx\le \|\frac{u^r}{r}\|_{L^6}\|\omega_\theta\|_{L^\frac{12}{5}}^2&\le \frac{1}{4}\|\nabla\omega_\theta\|_{L^2}^2+C\|\Gamma\|_{L^2}^\frac{4}{3}\|\omega_\theta\|_{L^2}^2.
\end{aligned}
\]
 Consequently, with the use of  \eqref{eq1_lem_rho_Linfty} and \eqref{eq1_t2lem_vorticity}, it follows from  \eqref{eq2_lem1-9} that
\begin{equation}\label{eq_gravity_omega_energy}
\frac{d}{dt}\|\omega\|_{L^2}^2
+\|\nabla\omega\|_{L^2}^2
\le
C(1+t)^{-1}\|\omega\|_{L^2}^2
+C(1+t)^{-\frac{3}{2}}.
\end{equation}

Fix $a>1$. Multiplying \eqref{eq_gravity_omega_energy} by $(1+t)^a$ and integrating over $(0,t)$, we obtain
\[
(1+t)^a\|\omega(\cdot,t)\|_{L^2}^2
\le
C
+C(1+t)^{a-1}\int_0^t\|\omega(\cdot,s)\|_{L^2}^2 ds
+C(1+t)^{a-\frac{1}{2}}.
\]
Due to \eqref{eq2_t2lem_decays}, this leads to \eqref{eq2_t2lem_vorticity}.
\end{proof}

\begin{lemma}\label{lem_gravity_omega_L4}
There exists $C>0$ such that, for all $t>0$,
\begin{equation}\label{eq_gravity_omega_L4}
\|\omega(\cdot,t)\|_{L^4}
\le
C(1+t)^{-\frac{5}{8}}.
\end{equation}
\end{lemma}

\begin{proof}
We revisit the $L^4$-estimate \eqref{eq_omega_L4_energy}.
Since $\nabla\phi=\phi_0\e_3$, the forcing term reduces to
$-\phi_0\int_{\R^3}\partial_r\rho\omega_\theta^3 dx$.
Integration by parts with respect to $r$ gives
\[
\begin{aligned}
-\phi_0\int_{\R^3}\partial_r\rho\omega_\theta^3 dx
&=
\phi_0\int_{\R^3}\rho\Gamma\omega_\theta^2 dx
+\frac{3\phi_0}{2}\int_{\R^3}
\rho\omega_\theta\partial_r(\omega_\theta^2) dx.
\end{aligned}
\]
By the Gagliardo--Nirenberg and Young inequalities, together with  \eqref{eq1_lem_rho_Linfty},  \eqref{eq_omega_L4_stretching}, \eqref{eq1_t2lem_vorticity}, and \eqref{eq2_t2lem_vorticity}, we obtain
\[
\begin{aligned}
-\phi_0\int_{\R^3}\partial_r\rho\,\omega_\theta^3\,dx
&\le \frac{1}{4}\|\nabla(\omega_\theta^2)\|_{L^2}^2
+C(1+t)^{-\frac{7}{2}},\\
\int_{\R^3}\frac{u^r}{r}\omega_\theta^4\,dx
&\le \frac{1}{4}\|\nabla(\omega_\theta^2)\|_{L^2}^2
+C(1+t)^{-\frac{7}{2}}.
\end{aligned}
\]
Set $y(t):=\|\omega_\theta(\cdot,t)\|_{L^4}^4$.
Substituting these estimates into \eqref{eq_omega_L4_energy} and using the
Gagliardo--Nirenberg inequality as in  \eqref{eq2_omega_L4_diff}, together with \eqref{eq2_t2lem_vorticity},
we obtain
\[
y'+C_0(1+t)^\frac{2}{3}y^\frac{5}{3}\le C(1+t)^{-\frac{7}{2}}.
\]
Applying Lemma~\ref{lem_ODI}, we obtain $y(t)\le C(1+t)^{-\frac{5}{2}}$, which proves \eqref{eq_gravity_omega_L4}.
\end{proof}

\subsection*{Proof of Theorem~\ref{THM2}}
Global existence of a unique regular solution is guaranteed by Theorem~\ref{THM1}. The temporal decay \eqref{eq1_thm2} is a direct consequence of Lemma~\ref{lem1-4} and Lemma~\ref{lem_rho_Linfty}.

We note that $\|\nabla u\|_{L^p}\sim \|\omega\|_{L^p}$ for $1<p<\infty$ \cite[Lemma 10.4.]{tsai2018LecturesNavierStokes}.  
Thus, via the Gagliardo--Nirenberg inequality, it holds that
\[
\|u\|_{L^\infty}
\le
C\|u\|_{L^2}^\frac{1}{7}\|\omega\|_{L^4}^\frac{6}{7}.
\]
Hence, \eqref{eq2_thm2} follows from \eqref{eq2_t2lem_decays} and \eqref{eq_omega_L4_decay}. Under the additional assumption $\nabla\phi=\phi_0\e_3$, \eqref{eq1_thm3} follows from  \eqref{eq2_t2lem_decays} and \eqref{eq_gravity_omega_L4}.\qed

\section{Self-similar asymptotics: Proof of Theorem~\ref{THM3}}
\label{sec:asymptotics}
Throughout this section, we assume the hypotheses of
Theorem~\ref{THM3}, in particular,
$\nabla\phi=\phi_0\e_3$ and the finite second-moment condition
\eqref{assume_moment1}. We show that the rescaled solution converges to the stationary profile
constructed in Lemma~\ref{lem:profile}.

We first record the higher-order decay estimates used below to obtain
uniform convergence from convergence in $L^{3/2}$ and $L^6$.
\begin{lemma}[Higher-order decay estimates]\label{lem_higher_order1}
There exists $C>0$ such that, for all $t>0$,
\begin{gather}
\|\Delta c(\cdot,t)\|_{L^2}
\le C(1+t)^{-\frac{7}{4}},
\qquad
\|\nabla\rho(\cdot,t)\|_{L^4}
\le C(1+t)^{-\frac{13}{8}},
\label{eq_higher}\\
\|\omega(\cdot,t)\|_{L^4}
\le C(1+t)^{-\frac{5}{8}}.
\label{eq2_higher}
\end{gather}
\end{lemma}

The first two estimates are proved in Appendix~\ref{appendix:higher_order}, while the last one
follows from Lemma~\ref{lem_gravity_omega_L4}.

\subsection{Rescaling and a priori uniform bounds}
We introduce the similarity variables $\tau:=\ln(1+t)$ and
$y:=x/\sqrt{1+t}$ and define the rescaled profiles based on the
decay rates established in Theorem~\ref{THM2}:
\begin{equation}\label{DEFRCU}
\begin{aligned}
R(y,\tau) &:= (1+t)^{\frac32}\rho(x,t),
\qquad Q(y,\tau) := (1+t)^{\frac32}c(x,t),\\
U(y,\tau) &:= (1+t)^{\frac12}u(x,t),
\qquad P(y,\tau) := (1+t)p(x,t).
\end{aligned}
\end{equation}
For brevity, we write
\[
S_\tau(y)
:=
S\left(
e^\frac{\tau}{2}y,
e^{-\frac{3}{2}\tau}R(y,\tau),
e^{-\frac{3}{2}\tau}Q(y,\tau)
\right).
\]
Then the rescaled system in $\R^3\times(0,\infty)$ reads
\begin{equation}\label{EQRCU}
\begin{cases}
\partial_\tau R-\Delta_yR-\dfrac12\nabla_y\cdot(yR)
+U\cdot\nabla_yR
=
-e^{-\frac32\tau}\nabla_y\cdot(RS_\tau\nabla_yQ),\\[1ex]
\partial_\tau Q-\Delta_yQ-\dfrac12\nabla_y\cdot(yQ)
+U\cdot\nabla_yQ
=
-e^{-\frac12\tau}RQ,\\[1ex]
\partial_\tau U-\Delta_yU-\dfrac12(y\cdot\nabla_y)U
-\dfrac12U+U\cdot\nabla_yU+\nabla_yP
=
\phi_0R\e_3,\\
\nabla_y\cdot U=0.
\end{cases}
\end{equation}
To obtain compactness in the similarity variables, we first control the spatial tails
through second-moment estimates.

\begin{lemma}\label{2NDMOMGRO}
There exists a constant $C>0$ such that, for all $\tau>0$,
\begin{equation}\label{momgro_RQ}
\int_{\R^3}|y|^{2} \big(R(y,\tau)+Q(y,\tau)\big) dy \le C.
\end{equation}
\end{lemma}
\begin{proof}
Set $m(t):=\int_{\R^3}|x|^2(\rho+c)(x,t)\,dx$.
By \eqref{DEFRCU}, it suffices to show $m(t)\le C(1+t)$.
Testing the equations for $\rho$ and $c$ by $|x|^2$, we obtain
\[
\begin{aligned}
m'(t)&\le C+2\int_{\R^3}x\cdot(S\nabla c)\rho\,dx
+2\int_{\R^3}(x\cdot u)(\rho+c)\,dx\\
&\le C+C\big(\|\rho\|_{L^\infty}^\frac{1}{2}
\|\nabla c\|_{L^2}+\|u\|_{L^\infty}\big)m^\frac{1}{2}(t)\\
&\le C+C\big((1+t)^{-2}+(1+t)^{-\frac12}\big)m^\frac{1}{2}(t)\\
&\le\frac12(1+t)^{-1}m(t)+C.
\end{aligned}
\]
Here we used H\"older's and Young's inequalities,
\eqref{eq1_sec3}, \eqref{eq2_sec3}, \eqref{eq1_thm2},
\eqref{eq4_lem2-2n}, and \eqref{eq1_thm3}.
Since $m(0)<\infty$ by \eqref{assume_moment1},
multiplication by $(1+t)^{-1/2}$ and integration yield the claim.
\end{proof}

Combining the moment estimates above with the decay estimates proved in
Theorem~\ref{THM2}, we obtain uniform bounds for the rescaled solution.

\begin{lemma}\label{UNIFBDRQU}
There exists $C>0$ such that, for all $p,q$ with $1\le p\le\infty$ and $2\le q\le \infty$, and for all $\tau>0$,
\begin{gather}
\|(R,Q)(\cdot,\tau)\|_{L^p\cap H^1}+\|(yR,yQ)(\cdot,\tau)\|_{L^2}\le C,\label{eq1_UNIFBDRQU}\\
\|U(\cdot,\tau)\|_{L^q\cap H^{1}}+\|P(\cdot,\tau)\|_{L^2}\le C.\label{eq2_UNIFBDRQU}
\end{gather}
Moreover,
\begin{equation}\label{eq3_UNIFBDRQU}
\int_{\R^3}R(y,\tau) dy=M
\quad\text{ for all }\,\tau>0,
\end{equation}
and there exists $M_\infty\in(0,\|c_0\|_{L^1}]$ such that
\begin{equation}\label{eq4_UNIFBDRQU}
\int_{\R^3}Q(y,\tau) dy
\searrow M_\infty
\quad\text{ as }\,\tau\to\infty.
\end{equation}
\end{lemma}

\begin{proof}
By \eqref{DEFRCU}, the bounds for $R$, $Q$ in $L^p$ follow from \eqref{eq1_lem2-2n} and 
\eqref{eq1_lem_rho_Linfty}. The bound for $U$ in $L^q$ follows from the interpolation between \eqref{eq2_t2lem_decays} and
\eqref{eq1_thm3}. Similarly, the bounds for $\nabla_yR$, $\nabla_yQ$,
and $\nabla_yU$ follow from \eqref{t4lem1_eq1},
\eqref{eq4_lem2-2n}, and \eqref{eq2_t2lem_vorticity}, respectively,
where we used $\|\nabla u\|_{L^2}=\|\omega\|_{L^2}$. The weighted bound in
\eqref{eq1_UNIFBDRQU} follows from
\eqref{momgro_RQ}. Indeed,
\[
\|yR(\cdot,\tau)\|_{L^2}^2+\|yQ(\cdot,\tau)\|_{L^2}^2
\le
\big(\|R(\cdot,\tau)\|_{L^\infty}+\|Q(\cdot,\tau)\|_{L^\infty}\big)
\int_{\R^3}|y|^2(R+Q)(y,\tau) dy
\le C.
\]
This completes the proof of \eqref{eq1_UNIFBDRQU}. 

Taking the divergence of the rescaled momentum equation in \eqref{EQRCU}, we obtain
\[
-\Delta_yP
=\partial_i\partial_j(U_iU_j)-\phi_0\partial_3R,\quad \mbox{ i.e. } \quad P= \mathcal{R}_{i}\mathcal{R}_{j}(U_iU_j)- \phi_0\partial_3(-\Delta)^{-1}R,
\]
where $\mathcal{R}_{i}$ denotes the Riesz transform.
Thus, the Calder\'on--Zygmund and
Hardy--Littlewood--Sobolev inequalities, together with the bounds for $R$ and $U$ obtained above, give
\[
\begin{aligned}
\|P(\cdot,\tau)\|_{L^2}
&\le
C\left(\|U(\cdot,\tau)\|_{L^4}^2
+\phi_0\|R(\cdot,\tau)\|_{L^\frac{6}{5}}\right)\le C,
\end{aligned}
\]
which proves \eqref{eq2_UNIFBDRQU}.

Finally, \eqref{DEFRCU} and \eqref{eq1_sec3} imply \eqref{eq3_UNIFBDRQU}.
Moreover, integrating the equation for $c$ over $\R^3$ gives
$
\frac{d}{dt}\int_{\R^3}c(x,t) dx
=-\int_{\R^3}\rho c dx\le 0.
$ 
Thus, the limit $M_\infty$ in \eqref{eq4_UNIFBDRQU} exists. 
Note that \eqref{eq1_thm2} yields
\[
\frac{d}{dt}\int_{\R^3}c dx
\ge
-\|\rho(t)\|_{L^\infty}\int_{\R^3}c dx
\ge
-C(1+t)^{-\frac{3}{2}}\int_{\R^3}c dx.
\]
As $c_0\not\equiv 0$, Gr\"onwall's inequality   gives  $\int_{\R^3}c(x,t) dx\ge
e^{-C}\|c_0\|_{L^1}>0$,
and hence $M_\infty>0$.
\end{proof}

\subsection{Integral formulation of the rescaled and stationary solutions}
To construct the stationary solution and to prove the convergence
towards it, we rewrite \eqref{EQRCU} in integral form. Throughout, $\mathbb{P}$
denotes the Leray projector onto divergence-free vector fields. 
It is bounded on $L^p$ for $1<p<\infty$
and self-adjoint on $L^2$. Moreover, it commutes with the
heat semigroup $e^{t\Delta}$ and with the dilations
$F\mapsto F(\lambda\,\cdot\,)$, $\lambda>0$.

The linear parts of \eqref{EQRCU} are governed by the Fokker--Planck operator
and the Oseen-type operator
\[
\mathcal{L}_R f:=-\Delta_y f-\tfrac{1}{2}\nabla_y\cdot(yf),
\qquad
\mathcal{L}_UF:=-\Delta_y F-\tfrac{1}{2}(y\cdot\nabla_y)F-\tfrac{1}{2}F,
\]
respectively. 
The associated semigroups admit explicit representations in terms of
the heat semigroup, from which the following smoothing estimates follow.
\begin{lemma}\label{lem:OU}
For $\tau\ge0$, let $t(\tau):=e^{\tau}-1$ and define
\begin{align}
    [S_R(\tau) f](y)&:=e^{\frac{3}{2}\tau} [e^{t(\tau)\Delta} f](e^{\tau/2}y), \label{eq:SR_rep} \\
    [S_U(\tau) F](y)&:=e^{\frac{1}{2}\tau} [e^{t(\tau)\Delta} F](e^{\tau/2}y). \label{eq:SU_rep}
\end{align}
Then the following hold.
\begin{enumerate}[label=(\roman*)]
    \item The families $(S_R(\tau))_{\tau\ge0}$ and $(S_U(\tau))_{\tau\ge0}$
    are strongly continuous semigroups on $L^p$ for every $1 \le p<\infty$,
    and $S_U(\tau)=e^{-\tau}S_R(\tau)$ componentwise. Moreover,
    $\mathbb{P} S_U(\tau)=S_U(\tau) \mathbb{P}$ for all $\tau\ge0$, and for
    $f,F\in\mathcal{S}(\R^3)$ the functions $b(\tau):=S_R(\tau)f$ and
    $B(\tau):=S_U(\tau)F$ solve
    \[
    \partial_\tau b+\mathcal{L}_R b=0,\qquad \partial_\tau B+\mathcal{L}_U B=0,
    \qquad b(0)=f,\quad B(0)=F.
    \]
    \item For  $1<p\le q<\infty$ and every appropriate
    vector or tensor field $G$, there exists $C>0$ such that for all $\tau>0$,
    \begin{align}
        \|\mathbb{P} S_U(\tau) F\|_{L^q} &\le C e^{\frac{1}{2}\tau\left(1-\frac{3}{q}\right)} (e^\tau-1)^{-\frac{3}{2}\left(\frac{1}{p}-\frac{1}{q}\right)} \|F\|_{L^p}, \label{eq:SU_Lq} \\
        \|\mathbb{P} S_U(\tau) \nabla_y \cdot G\|_{L^q} &\le C e^{\frac{1}{2}\tau\left(1-\frac{3}{q}\right)} (e^\tau-1)^{-\frac{1}{2}-\frac{3}{2}\left(\frac{1}{p}-\frac{1}{q}\right)} \|G\|_{L^p}, \label{eq:SU_div} \\
        \|S_R(\tau) \nabla_y \cdot G\|_{L^q} &\le C e^{\frac{3}{2}\tau\left(1-\frac{1}{q}\right)} (e^\tau-1)^{-\frac{1}{2}-\frac{3}{2}\left(\frac{1}{p}-\frac{1}{q}\right)} \|G\|_{L^p}. \label{eq:SR_div}
    \end{align}
    Moreover, for any $1\le p\le q\le\infty$ there exists $C>0$ such that for all $\tau>0$,
    \begin{equation}\label{eq:SR_Lq}
    \|S_R(\tau) f\|_{L^q} \le C e^{\frac{3}{2}\tau\left(1-\frac{1}{q}\right)} (e^\tau-1)^{-\frac{3}{2}\left(\frac{1}{p}-\frac{1}{q}\right)} \|f\|_{L^p}.
    \end{equation}
\end{enumerate}
\end{lemma}

The proof of Lemma~\ref{lem:OU} is elementary and is given in Appendix~\ref{appendix:semigroups}. Using Lemma~\ref{lem:OU}, we rewrite \eqref{EQRCU} in the integral form.

\begin{lemma}\label{lem:mild}
Let $(R,Q,U)$ be as in \eqref{DEFRCU}. For all $0\le\tau_{0}\le\tau$,
\begin{equation}\label{eq:mild}
\begin{aligned}
R(\tau)&=S_{R}(\tau-\tau_{0})R(\tau_{0})-\int_{\tau_{0}}^{\tau}S_{R}(\tau-\sigma)\nabla_{y}\cdot\Big[RU+e^{-\frac{3}{2}\sigma}RS_{\sigma}\nabla_{y}Q\Big](\sigma) d\sigma,\\
Q(\tau)&=S_{R}(\tau-\tau_{0})Q(\tau_{0})-\int_{\tau_{0}}^{\tau}S_{R}(\tau-\sigma)\Big[\nabla_{y}\cdot(QU)+e^{-\frac{1}{2}\sigma}RQ\Big](\sigma) d\sigma,\\
U(\tau)&=S_{U}(\tau-\tau_{0})U(\tau_{0})+\int_{\tau_{0}}^{\tau}\mathbb{P}S_{U}(\tau-\sigma)\Big[-\nabla_{y}\cdot(U\otimes U)+\phi_{0}R\e_{3}\Big](\sigma) d\sigma,
\end{aligned}
\end{equation}
where the integrals in the first two equations converge absolutely in
$L^{3/2}$, and the integral in the last equation in $L^6$.
\end{lemma}
\begin{proof}
For $s\ge0$, define the dilations
$\Lambda_s h:=(1+s)^{\frac32}h(\sqrt{1+s}\,\cdot)$ and
$\Lambda_s^U H:=(1+s)^{\frac12}H(\sqrt{1+s}\,\cdot)$.
For $0\le s\le t$, with $\tau=\ln(1+t)$ and
$\sigma=\ln(1+s)$, the heat semigroup scaling identity
and \eqref{eq:SR_rep}--\eqref{eq:SU_rep} give
\begin{equation}\label{eq:conjugation}
S_R(\tau-\sigma)\Lambda_s
=\Lambda_t e^{(t-s)\Delta},
\qquad
S_U(\tau-\sigma)\Lambda_s^U
=\Lambda_t^U e^{(t-s)\Delta}.
\end{equation}
By \eqref{DEFRCU}, $\Lambda_t[\rho(t)]=R(\tau)$,
$\Lambda_t[c(t)]=Q(\tau)$, and
$\Lambda_t^U[u(t)]=U(\tau)$.
Apply $\Lambda_t$, respectively $\Lambda_t^U$, to the Duhamel
formulas for the regular solution $(\rho,c,u)$.
Under $ds=(1+s)d\sigma$, the nonlinear terms transform as in
\eqref{EQRCU}; in particular,
\[
e^{-\frac32\sigma}
\nabla_y\cdot(RS_\sigma\nabla_yQ)(\sigma)
=(1+s)\Lambda_s\big[\nabla\cdot(\rho S\nabla c)(s)\big].
\]
Since $\mathbb P$ commutes with these dilations,
\eqref{eq:conjugation} yields \eqref{eq:mild}.
The absolute convergence follows from
\eqref{eq:SU_Lq}--\eqref{eq:SR_Lq} and Lemma~\ref{UNIFBDRQU}.
\end{proof}

It is convenient to represent the nonlinear terms in \eqref{eq:mild} via the
following operators. For $-\infty\le\tau_{0}<\tau<\infty$ and functions
$f,F,\widetilde F$ defined on $(\tau_{0},\tau)$ we set
\begin{equation}\label{def:operators}
\begin{aligned}
\mathcal{L}_{\tau_{0}}[f](\tau)&:=\phi_{0}\int_{\tau_{0}}^{\tau}\mathbb{P}S_{U}(\tau-\sigma)\big(f(\sigma)\e_{3}\big) d\sigma,
\\
\mathcal{N}_{\tau_{0}}[F,\widetilde{F}](\tau)&:=-\int_{\tau_{0}}^{\tau}\mathbb{P}S_{U}(\tau-\sigma)\nabla_{y}\cdot\big(F(\sigma)\otimes\widetilde{F}(\sigma)\big) d\sigma,
\\
\mathcal{M}_{\tau_{0}}[f,F](\tau)&:=-\int_{\tau_{0}}^{\tau}S_{R}(\tau-\sigma)\nabla_{y}\cdot\big(f(\sigma)F(\sigma)\big) d\sigma,
\end{aligned}
\end{equation}
whenever the integrals converge. With this notation and 
\[
\begin{aligned}
\mathcal{P}_{1}^{\tau_{0}}(\tau)
&:=\int_{\tau_{0}}^{\tau}
S_{R}(\tau-\sigma)e^{-\frac{3}{2}\sigma}
\nabla_{y}\cdot(RS_{\sigma}\nabla_{y}Q)(\sigma) d\sigma,\\
\mathcal{P}_{2}^{\tau_{0}}(\tau)
&:=\int_{\tau_{0}}^{\tau}
S_{R}(\tau-\sigma)e^{-\frac{1}{2}\sigma}
(RQ)(\sigma) d\sigma,
\end{aligned}
\]
the integral formulation \eqref{eq:mild} reads, for $0\le\tau_{0}\le\tau$,
\begin{equation}\label{eq:mild_op}
\begin{aligned}
R(\tau)&=S_{R}(\tau-\tau_{0})R(\tau_{0})+\mathcal{M}_{\tau_{0}}[R,U](\tau)-\mathcal{P}_{1}^{\tau_{0}}(\tau),\\
Q(\tau)&=S_{R}(\tau-\tau_{0})Q(\tau_{0})+\mathcal{M}_{\tau_{0}}[Q,U](\tau)-\mathcal{P}_{2}^{\tau_{0}}(\tau),\\
U(\tau)&=\mathbb{P}S_{U}(\tau-\tau_{0})U(\tau_{0})+\mathcal{L}_{\tau_{0}}[R](\tau)+\mathcal{N}_{\tau_{0}}[U,U](\tau).
\end{aligned}
\end{equation}
If $f,F,\widetilde F$ do not depend on time and $\tau_{0}=-\infty$, the
substitution $s=\tau-\sigma$ shows that the right-hand sides of
\eqref{def:operators} do not depend on $\tau$ either, and we simply write
\begin{equation}\label{def:operators_stat}
\begin{aligned}
\mathcal{L}[f]:=\phi_{0}\int_{0}^{\infty}\mathbb{P}S_{U}(s)(f\e_{3})& ds,\quad
\mathcal{N}[F,\widetilde F]:=-\int_{0}^{\infty}\mathbb{P}S_{U}(s)\nabla_{y}\cdot(F\otimes\widetilde F) ds,\\
\mathcal{M}[f,F]&:=-\int_{0}^{\infty}S_{R}(s)\nabla_{y}\cdot(fF) ds.
\end{aligned}
\end{equation}
Let 
$
G(y):=(4\pi)^{-\frac{3}{2}}e^{-|y|^{2}/4}
$
denote the normalized Gaussian, so that $\int_{\R^3}G dy=1$. The next lemma gives the large-time limit of the scalar semigroup $S_R$ and
will be used in Lemma~\ref{lem:convergence} to estimate the terms
containing the data at $\tau_0$.

\begin{lemma}\label{lem:SR_asymp}
Let $f\in L^1$ with $|y|f\in L^1$, and set $m:=\int_{\R^3}f dy$. Then
\begin{equation}\label{eq:SR_asymp}
\lim_{t\to\infty}\|S_{R}(t)f-mG\|_{L^\frac{3}{2}}=0.
\end{equation}
Moreover, $S_{R}(t)G=G$ for all $t\ge0$.
\end{lemma}
\begin{proof}
Let $\theta:=e^{t}-1$ and
$K_\theta(x):=(4\pi\theta)^{-3/2}e^{-|x|^{2}/4\theta}$.
It is a standard property of the heat semigroup that, for
$f\in L^1$ with $|x|f\in L^1$,
\[
\|e^{\theta\Delta}f-mK_{\theta}\|_{L^{\frac{3}{2}}}
\le C\theta^{-1}\||x|f\|_{L^1}.
\]
Set
\[
G_t(y):=e^{\frac{3}{2}t}K_{\theta}(ye^{t/2})
=\big(4\pi(1-e^{-t})\big)^{-\frac{3}{2}}
\exp\Big(-\frac{|y|^{2}}{4(1-e^{-t})}\Big).
\]
By \eqref{eq:SR_rep} and the change of variables $x=ye^{t/2}$,
\[
\|S_R(t)f-mG_t\|_{L^{\frac{3}{2}}}
=e^{\frac{1}{2}t}
\|e^{\theta\Delta}f-mK_{\theta}\|_{L^{\frac{3}{2}}}
\le
Ce^{\frac{1}{2}t}(e^{t}-1)^{-1}\||x|f\|_{L^1}
\to0
\]
as $t\to\infty$. Since $G_t\to G$ pointwise as $t\to\infty$ and
$G_t$ is dominated by $CG(y/\sqrt2)$ for $t\ge\ln2$,
 $G_{t}\to G$ in $L^{3/2}$ by dominated convergence, and \eqref{eq:SR_asymp} follows. Finally, $e^{\theta\Delta}G=K_{1+\theta}=K_{e^{t}}$, so that $[S_{R}(t)G](y)=e^{\frac{3}{2}t}K_{e^{t}}(ye^{t/2})=G(y)$.
\end{proof}

\begin{lemma}\label{lem:trilinear}
Let
\begin{equation}\label{def:kernels}
\mathcal{T}_{U}(t):=e^{\frac{1}{4}t}(e^{t}-1)^{-\frac{3}{4}},\qquad \mathcal{T}_{R}(t):=e^{\frac{1}{2}t}(e^{t}-1)^{-\frac{3}{4}},\qquad t>0.
\end{equation}
Then $\mathcal{T}_{U},\mathcal{T}_{R}\in L^1(0,\infty)$ and there exists $K_{0}>0$ such that, for all $t>0$,
\begin{equation}\label{eq:kernelbounds}
\begin{aligned}
\|\mathbb{P}S_{U}(t)(f\e_{3})\|_{L^6}&\le K_{0}\mathcal{T}_{U}(t)\|f\|_{L^\frac{3}{2}},\\
\|\mathbb{P}S_{U}(t)\nabla_{y}\cdot(F\otimes\widetilde F)\|_{L^6}&\le K_{0}\mathcal{T}_{U}(t)\|F\|_{L^6}\|\widetilde F\|_{L^6},\\
\|S_{R}(t)\nabla_{y}\cdot(fF)\|_{L^\frac{3}{2}}&\le K_{0}\mathcal{T}_{R}(t)\|f\|_{L^\frac{3}{2}}\|F\|_{L^6}.
\end{aligned}
\end{equation}
Consequently, with $K_1=K_{2}:=K_{0}\|\mathcal{T}_{U}\|_{L^1(0,\infty)}$ and $K_{3}:=K_{0}\|\mathcal{T}_{R}\|_{L^1(0,\infty)}$, the first two integrals in \eqref{def:operators} converge absolutely
in $L^6$ and the last in $L^{3/2}$ whenever the right-hand sides below, \eqref{est:buoy}--\eqref{est:cell}, are finite, and for every $-\infty\le\tau_{0}<\tau<\infty$
\begin{align}
\|\mathcal{L}_{\tau_{0}}[f](\tau)\|_{L^6} &\le \phi_{0}K_1\sup_{\tau_{0}<\sigma<\tau}\|f(\sigma)\|_{L^\frac{3}{2}},\label{est:buoy}\\
\|\mathcal{N}_{\tau_{0}}[F,\widetilde{F}](\tau)\|_{L^6} &\le K_{2}\sup_{\tau_{0}<\sigma<\tau}\|F(\sigma)\|_{L^6}\sup_{\tau_{0}<\sigma<\tau}\|\widetilde{F}(\sigma)\|_{L^6},\label{est:tens}\\
\|\mathcal{M}_{\tau_{0}}[f,F](\tau)\|_{L^\frac{3}{2}} &\le K_{3}\sup_{\tau_{0}<\sigma<\tau}\|f(\sigma)\|_{L^\frac{3}{2}}\sup_{\tau_{0}<\sigma<\tau}\|F(\sigma)\|_{L^6}.\label{est:cell}
\end{align}
The same bounds hold for the time-independent operators \eqref{def:operators_stat}, with the suprema replaced by the norms.
\end{lemma}
\begin{proof}
The three bounds in \eqref{eq:kernelbounds} are \eqref{eq:SU_Lq} with $(p,q)=(\frac{3}{2},6)$, \eqref{eq:SU_div} with $(p,q)=(3,6)$ and \eqref{eq:SR_div} with $(p,q)=(\frac{6}{5},\frac{3}{2})$, combined with H\"older's inequalities $\|F\otimes\widetilde{F}\|_{L^3}
\le\|F\|_{L^6}\|\widetilde{F}\|_{L^6}$
and
$\|fF\|_{L^{6/5}}
\le\|f\|_{L^\frac{3}{2}}\|F\|_{L^6}$.

A direct computation gives, for $a<b<1$,
$
\int_{0}^{\infty}e^{a\tau}(e^{\tau}-1)^{-b} d\tau<\infty,
$
and thus $\mathcal{T}_{U},\mathcal{T}_{R}\in L^1(0,\infty)$. The remaining assertions follow by integrating \eqref{eq:kernelbounds} in $\sigma$. 
\end{proof}

Passing to the limit $\tau\to\infty$ in the Duhamel terms of \eqref{eq:mild_op}
requires the following $\limsup$ version of Young's convolution inequality.

\begin{lemma}\label{lem:tail}
Let $\tau_{0}\in\R$, $0\le\mathcal{T}\in L^1(0,\infty)$,
and $0\le\zeta\in L^{\infty}(\tau_{0},\infty)$. Then
\[
\limsup_{\tau\to\infty}\int_{\tau_{0}}^{\tau}\mathcal{T}(\tau-\sigma)\zeta(\sigma) d\sigma\le\|\mathcal{T}\|_{L^1(0,\infty)}\limsup_{\sigma\to\infty}\zeta(\sigma).
\]
\end{lemma}
\begin{proof}
For $T>0$ and $\tau>\tau_{0}+T$, split the integral at $\sigma=\tau-T$. The part over $(\tau_{0},\tau-T)$ is at most $\|\zeta\|_{L^{\infty}}\int_{T}^{\infty}\mathcal{T}$, and the part over $(\tau-T,\tau)$ is at most $\|\mathcal{T}\|_{L^1}\sup_{\sigma\ge\tau-T}\zeta(\sigma)$. Taking the limit superior as $\tau\to\infty$ and then letting
$T\to\infty$, we obtain the desired conclusion.
\end{proof}
 
 The next lemma shows that smallness of $\phi_0M$ yields a small
eventual $L^6$-bound for $U$. The constants depend only on those in
Lemma~\ref{lem:OU}(ii), Lemma~\ref{lem:trilinear}, and the interpolation
inequalities; in particular, they are independent of $\phi_0$ and the
initial data.

\begin{lemma}\label{lem:eventual}
There exist universal constants $C_{*}>0$ and $\epsilon_{1}\in(0,1]$ with the following properties.
\begin{enumerate}[label=(\roman*)]
\item For every solution as in Theorem~\ref{THM2} with $\nabla\phi=\phi_{0}\e_{3}$,
\begin{equation}\label{eq:eventual_RU2}
\begin{aligned}
\limsup_{\tau\to\infty}\|R(\cdot,\tau)\|_{L^p}
&\le C_{*}M,\qquad p\in\Big\{\frac{3}{2},2\Big\},\\
\limsup_{\tau\to\infty}\|U(\cdot,\tau)\|_{L^2}
&\le C_{*}\phi_{0}M.
\end{aligned}
\end{equation}
\item If in addition $\phi_{0}M\le\epsilon_{1}$, then
\begin{equation}\label{eq:eventual_U6}
\limsup_{\tau\to\infty}\|U(\cdot,\tau)\|_{L^6}\le C_{*}\phi_{0}M.
\end{equation}
\end{enumerate}
\end{lemma}
\begin{proof}
Throughout the proof, all constants are independent of $\phi_0$ and $M$.
Testing the equation for $\rho$ in \eqref{main} with $\rho$,
\[
\frac{d}{dt}\|\rho\|_{L^2}^{2}+2\|\nabla\rho\|_{L^2}^{2}=2\int_{\R^3}\rho\nabla\rho\cdot(S\nabla c) dx
\le 2\|S\|_{L^{\infty}}\|\nabla\rho\|_{L^2}\|\rho\|_{L^4}\|\nabla c\|_{L^4}.
\]
By the Gagliardo--Nirenberg inequality $\|\rho\|_{L^4}^{2}\le C\|\nabla\rho\|_{L^2}^{3/2}\|\rho\|_{L^2}^{1/2}$, Young's inequality, and the boundedness of $S$,
\begin{equation}\label{eq:L2_rho_ODI}
\frac{d}{dt}\|\rho\|_{L^2}^{2}+\|\nabla\rho\|_{L^2}^{2}\le C_0\|\nabla c\|_{L^4}^8\|\rho\|_{L^2}^{2}.
\end{equation}
Fix $T>0$. Define $h(t):=C_0\int_T^t \|\nabla c(\cdot,s)\|_{L^4}^8 ds$ and
 write $h_\infty:=\lim_{t\to\infty}h(t)$, which is finite by \eqref{t2eq1_nablac_L4}. The interpolation inequality with \eqref{eq1_sec3} gives 
$
\|\nabla\rho\|_{L^2}^{2}\ge C_1 M^{-\frac{4}{3}}\|\rho\|_{L^2}^\frac{10}{3}
$
for some universal $C_1>0$. For $t\ge T$ set 
$
z(t):=e^{-h(t)}\|\rho(\cdot,t)\|_{L^2}^{2}$.  
 Then by \eqref{eq:L2_rho_ODI} and $h(t)\ge0$, it follows that
\[
z'\le-e^{-h(t)}\|\nabla\rho\|_{L^2}^{2}\le-C_1M^{-\frac{4}{3}}e^{\frac{2}{3}h(t)}z^\frac{5}{3}\le-C_1M^{-\frac{4}{3}}z^\frac{5}{3},
\]
i.e.  $\frac{d}{dt}z^{-2/3}\ge\frac{2C_1}{3}M^{-4/3}$, and integrating over $(T,t)$ gives 
$
z(t)\le C_2^2M^{2}(t-T)^{-\frac{3}{2}},
$
where $C_2:=(3/(2C_1))^{3/4}$. Hence,
\begin{equation}\label{eq:L2_rho_sharp}
\|\rho(\cdot,t)\|_{L^2}\le C_{2}e^{\frac{1}{2}h_\infty}M(t-T)^{-\frac{3}{4}}\quad\text{ for all }\,t>T.
\end{equation}
By \eqref{DEFRCU}, $\|R(\cdot,\tau)\|_{L^2}=(1+t)^{3/4}\|\rho(\cdot,t)\|_{L^2}$. Hence \eqref{eq:L2_rho_sharp} gives, for every $T>0$,
$
\limsup_{\tau\to\infty}\|R(\tau)\|_{L^2}\le C_{2}e^{\frac{1}{2}h_\infty}M$. Since $\lim_{T\to\infty}h_\infty=0$ and $T$ can be chosen arbitrarily large,
$
\limsup_{\tau\to\infty}\|R(\tau)\|_{L^2}\le C_{2}M.
$
 Since $R\ge0$ has mass $M$ by \eqref{eq3_UNIFBDRQU}, interpolation gives $\|R(\tau)\|_{L^{3/2}}\le M^{1/3}\|R(\tau)\|_{L^2}^{2/3}$, whence 
 $
 \limsup_{\tau\to\infty}\|R(\tau)\|_{L^\frac{3}{2}}\le C_{2}^{2/3}M.
 $
Similarly, testing the equation for $u$ in \eqref{main} with $u$ and using $\nabla\phi=\phi_{0}\e_{3}$, $\nabla\cdot u=0$,
\[
\frac{1}{2}\frac{d}{dt}\|u\|_{L^2}^{2}+\|\nabla u\|_{L^2}^{2}=\phi_{0}\int_{\R^3}\rho u_{3} dx\le\phi_{0}\|\rho\|_{L^2}\|u\|_{L^2},
\]
so that, for $t\ge T$, by \eqref{eq:L2_rho_sharp},
\[
\|u(t)\|_{L^2}\le\|u(T)\|_{L^2}+\phi_{0}\int_{T}^{t}\|\rho(s)\|_{L^2} ds\le\|u(T)\|_{L^2}+4C_{2}e^{\frac{1}{2}h_\infty}\phi_{0}M(t-T)^\frac{1}{4},
\]
and therefore, by \eqref{DEFRCU},
\[
\|U(\cdot,\tau)\|_{L^2}=(1+t)^{-\frac{1}{4}}\|u(\cdot,t)\|_{L^2}\le(1+t)^{-\frac{1}{4}}\|u(T)\|_{L^2}+4C_{2}e^{\frac{1}{2}h_\infty}\phi_{0}M.
\]
Taking the limit superior $\tau\to\infty$ and then $T\to\infty$ gives 
$
\limsup_{\tau\to\infty}\|U(\tau)\|_{L^2}\le4C_{2}\phi_{0}M.
$
 This proves (i) with $C_{*}\ge\max\{C_{2},C_{2}^{2/3},4C_{2}\}$.

Next, in similarity variables, the equation for $U$ in \eqref{EQRCU} tested with $U$ gives
\begin{equation}\label{eq:energy_similarity}
\frac{1}{2}\frac{d}{d\tau}\|U\|_{L^2}^{2}+\|\nabla_{y}U\|_{L^2}^{2}+\frac{1}{4}\|U\|_{L^2}^{2}=\phi_{0}\int_{\R^3}RU_{3} dy\le\phi_{0}\|R\|_{L^2}\|U\|_{L^2}.
\end{equation}
Let $\eta\in(0,1]$. By the estimates above there is $\tau_{1}=\tau_{1}(\eta)$ such that $\|R(\sigma)\|_{L^2}\le(C_{2}+\eta)M$, $\|R(\sigma)\|_{L^\frac{3}{2}}\le(C_{2}^{2/3}+\eta)M$ and $\|U(\sigma)\|_{L^2}\le(4C_{2}+\eta)\phi_{0}M$ for all $\sigma\ge\tau_{1}$. Integrating \eqref{eq:energy_similarity} over $(\tau_{1},\tau_{1}+1)$,
\[
\int_{\tau_{1}}^{\tau_{1}+1}\|\nabla_{y}U(\sigma)\|_{L^2}^{2} d\sigma\le\frac{1}{2}(4C_{2}+\eta)^{2}(\phi_{0}M)^{2}+(C_{2}+\eta)(4C_{2}+\eta)(\phi_{0}M)^{2}\le C_{3}(\phi_{0}M)^{2},
\]
with universal $C_{3}>0$. Hence there is $\tau_{*}\in[\tau_{1},\tau_{1}+1]$ with $\|\nabla_{y}U(\tau_{*})\|_{L^2}^{2}\le C_{3}(\phi_{0}M)^{2}$, and the Sobolev inequality $\|F\|_{L^6}\le C_{4}\|\nabla_{y}F\|_{L^2}$ gives
\begin{equation}\label{eq:goodtime}
\|U(\tau_{*})\|_{L^6}\le C_{4}\sqrt{C_{3}}\phi_{0}M,\qquad \|U(\tau_{*})\|_{L^2}\le(4C_{2}+1)\phi_{0}M.
\end{equation}
For $\tau\ge\tau_{*}$ let $a(\tau):=\sup_{\tau_{*}\le\sigma\le\tau}\|U(\sigma)\|_{L^6}$, which is finite, nondecreasing, and continuous, since $u\in C((0,\infty);H^{1})$. By Lemma~\ref{lem:mild}, in the form \eqref{eq:mild_op} with $\tau_{0}=\tau_{*}$,
\[
U(\tau)=\mathbb{P}S_{U}(\tau-\tau_{*})U(\tau_{*})+\mathcal{L}_{\tau_{*}}[R](\tau)+\mathcal{N}_{\tau_{*}}[U,U](\tau).
\]
For the first term we use \eqref{eq:SU_Lq} with $(p,q)=(6,6)$ when $\tau-\tau_{*}\le1$ and with $(p,q)=(2,6)$ when $\tau-\tau_{*}\ge1$ to obtain, for some $C_5\ge1$,
\[
\|\mathbb{P}S_{U}(\tau-\tau_{*})U(\tau_{*})\|_{L^6}\le C_{5}\big(\|U(\tau_{*})\|_{L^6}+\|U(\tau_{*})\|_{L^2}\big).
\]
Together with \eqref{est:buoy}, \eqref{est:tens} and \eqref{eq:goodtime} we obtain, for all $\tau\ge\tau_{*}$,
\begin{equation}\label{eq:bootstrap}
a(\tau)\le\varepsilon+K_{2}a(\tau)^{2},\quad\text{ where }\,
\varepsilon:=C_{**}\phi_{0}M,
\end{equation}
with the universal constant
$
C_{**}:=C_{5}\big(C_{4}\sqrt{C_{3}}+4C_{2}+1\big)+K_1\big(C_{2}^{2/3}+1\big).
$
Let $\epsilon_{1}:=\min\{1,1/(8K_{2}C_{**})\}$ and assume $\phi_{0}M\le\epsilon_{1}$, so that $\varepsilon\le1/(8K_{2})$. Consider 
$
I:=\big\{\tau\ge\tau_{*}\,|\,a(\tau)\le 1/2K_2\big\}.
$ Since $a(\tau_{*})=\|U(\tau_{*})\|_{L^6}\le\varepsilon$, we have $\tau_{*}\in I$. Thus, $I$ is closed by continuity of $a$, and for $\tau\in I$, \eqref{eq:bootstrap} gives $a(\tau)\le\varepsilon+\frac{1}{2}a(\tau)$, that is,  
$
a(\tau)\le2\varepsilon<1/{2K_{2}},
$
 so that $I$ is also open in $[\tau_{*},\infty)$. Hence $I=[\tau_{*},\infty)$ and
$
\sup_{\tau\ge\tau_{*}}\|U(\tau)\|_{L^6}\le2\varepsilon\le2C_{**}\phi_{0}M.
$
This proves (ii) with $C_{*}:=\max\{C_{2},C_{2}^{2/3},4C_{2},2C_{**}\}$.
\end{proof}

We construct the solution $(\bar R,\bar Q,\bar U)$ of the
stationary integral equations associated with \eqref{prof-RU1}.

\begin{lemma}\label{lem:profile}
Let $K_G:=\|G\|_{L^{3/2}}$, let $K_1,K_{2},K_{3}$ be as in Lemma~\ref{lem:trilinear}, and set
\begin{equation}\label{def:radii}
\ell_{R}:=\frac{1}{8\phi_{0}K_1\max\{K_{2},K_{3}\}},\qquad
\ell_{U}:=2\phi_{0}K_1\ell_{R}=\frac{1}{4\max\{K_{2},K_{3}\}},
\end{equation}
so that
\begin{equation}\label{eq:smallness}
K_{2}\ell_{U}\le\frac{1}{4}
\qquad\text{and}\qquad
K_{3}\ell_{U}=2\phi_{0}K_1K_{3}\ell_{R}\le\frac{1}{4}.
\end{equation}
Let $M,M_{\infty}>0$ and assume
\begin{equation}\label{def:Lambda0}
\phi_{0}M\le\Lambda_{0}:=\frac{1}{16K_1K_G\max\{K_{2},K_{3}\}}
\qquad(\text{equivalently}\quad K_GM\le\tfrac12\ell_{R}).
\end{equation}
Then there exists a unique triple $(\bar R,\bar Q,\bar U)$ with
\[
\begin{aligned}
&\bar R\in\mathcal{B}_{R}:=\big\{f\in L^\frac{3}{2}\,\big|\,\|f\|_{L^\frac{3}{2}}\le\ell_{R}\big\},\qquad
\bar Q\in L^\frac{3}{2},\\
&\bar U\in\mathcal{B}_{U}:=\big\{F\in L^6\,\big|\,\nabla_{y}\cdot F=0,\ \|F\|_{L^6}\le\ell_{U}\big\},
\end{aligned}
\]
solving the integral formulation of   \eqref{prof-RU1}
\begin{align}
\bar R&=MG+\mathcal{M}[\bar R,\bar U],\label{eq:stat_R}\\
\bar Q&=M_{\infty}G+\mathcal{M}[\bar Q,\bar U],\label{eq:stat_Q}\\
\bar U&=\mathcal{L}[\bar R]+\mathcal{N}[\bar U,\bar U],\label{eq:stat_U}
\end{align}
 and 
\begin{equation}\label{eq:aposteriori}
\|\bar R\|_{L^\frac{3}{2}}\le\frac{4}{3}K_GM,\qquad
\|\bar Q\|_{L^\frac{3}{2}}\le\frac{4}{3}K_GM_{\infty},\qquad
\|\bar U\|_{L^6}\le\frac{8}{3}\phi_{0}K_1K_GM.
\end{equation}
Moreover, for every $t>0$,
\begin{equation}\label{eq:stat_semigroup}
\begin{aligned}
\bar R&=S_{R}(t)\bar R+\int_{0}^{t}S_{R}(\sigma)\bar f_{R} d\sigma, &&\bar f_{R}:=-\nabla_{y}\cdot(\bar R\bar U),\\
\bar Q&=S_{R}(t)\bar Q+\int_{0}^{t}S_{R}(\sigma)\bar f_{Q} d\sigma, &&\bar f_{Q}:=-\nabla_{y}\cdot(\bar Q\bar U),\\
\bar U&=\mathbb{P}S_{U}(t)\bar U+\int_{0}^{t}\mathbb{P}S_{U}(\sigma)\bar g d\sigma, &&\bar g:=\phi_{0}\bar R\e_{3}-\nabla_{y}\cdot(\bar U\otimes\bar U),
\end{aligned}
\end{equation}
and   as $t\to\infty$,
\begin{equation}\label{eq:stat_limits}
S_{R}(t)\bar R\to MG,\quad S_{R}(t)\bar Q\to M_{\infty}G\quad\mbox{in }L^\frac{3}{2},\qquad
\mathbb{P}S_{U}(t)\bar U\to0\quad\mbox{in }L^6.
\end{equation}
\end{lemma}

\begin{proof}
For $f\in\mathcal B_R$, define
$\Psi_f(F):=\mathcal L[f]+\mathcal N[F,F]$ on $\mathcal B_U$.
Its values are divergence-free, and \eqref{est:buoy},
\eqref{est:tens}, and \eqref{eq:smallness} give
$\|\Psi_f(F)\|_{L^6}
\le\phi_0K_1\ell_R+K_2\ell_U^2\le3\ell_U/4$ and
\begin{equation}\label{eq:PsiLip}
\|\Psi_f(F)-\Psi_f(\widetilde F)\|_{L^6}
\le2K_2\ell_U\|F-\widetilde F\|_{L^6}
\le\frac12\|F-\widetilde F\|_{L^6}.
\end{equation}
Thus $\Psi_f$ has a unique fixed point
$\mathcal U[f]\in\mathcal B_U$.
Applying \eqref{est:buoy} and \eqref{eq:PsiLip} to the fixed
point equations yields
\begin{equation}\label{eq:ULip}
\|\mathcal U[f]-\mathcal U[\widetilde f]\|_{L^6}
\le2\phi_0K_1\|f-\widetilde f\|_{L^{\frac32}}.
\end{equation}
Since $\mathcal U[0]=0$, we also have
\begin{equation}\label{eq:ULip0}
\|\mathcal U[f]\|_{L^6}
\le2\phi_0K_1\|f\|_{L^{\frac32}}.
\end{equation}
For $\Phi(f):=MG+\mathcal M[f,\mathcal U[f]]$, the bounds
\eqref{est:cell}, \eqref{eq:ULip}, \eqref{def:Lambda0},
and \eqref{eq:smallness} imply
\[
\begin{aligned}
\|\Phi(f)\|_{L^{\frac32}}
&\le K_GM+K_3\ell_R\ell_U\le\frac34\ell_R,\\
\|\Phi(f)-\Phi(\widetilde f)\|_{L^{\frac32}}
&\le(K_3\ell_U+2\phi_0K_1K_3\ell_R)
\|f-\widetilde f\|_{L^{\frac32}}
\le\frac12\|f-\widetilde f\|_{L^{\frac32}}.
\end{aligned}
\]
Hence $\Phi$ has a unique fixed point $\bar R\in\mathcal B_R$,
and $\bar U:=\mathcal U[\bar R]$ solves \eqref{eq:stat_U}.
Any other pair solving \eqref{eq:stat_R} and \eqref{eq:stat_U}
in these balls satisfies $U=\mathcal U[R]$ and $R=\Phi(R)$,
and therefore equals $(\bar R,\bar U)$.
For this $\bar U$, the map
$Q\mapsto M_\infty G+\mathcal M[Q,\bar U]$
is a contraction on $L^{3/2}$ with constant at most
$K_{3}\|\bar U\|_{L^6}\le K_3\ell_U\le1/4$, yielding the unique $\bar Q$.
Since $K_3\ell_U\le1/4$, \eqref{eq:stat_R} and
\eqref{eq:stat_Q} give the first two bounds in
\eqref{eq:aposteriori}.
The third follows from the first bound and \eqref{eq:ULip0}.

By Lemma~\ref{lem:trilinear},
$\sigma\mapsto S_R(\sigma)\bar f_R$ is Bochner integrable
on $(0,\infty)$ with values in $L^{3/2}$.
Since $S_R(t)$ is bounded on $L^{3/2}$ for each fixed $t>0$ by \eqref{eq:SR_Lq},
the semigroup property and $S_R(t)G=G$ give
\[
S_{R}(t)\bar R=MG+\int_{0}^{\infty}S_{R}(t+\sigma)\bar f_{R} d\sigma=MG+\int_{t}^{\infty}S_{R}(\sigma)\bar f_{R} d\sigma.
\]
Subtracting this from \eqref{eq:stat_R} yields the first
identity in \eqref{eq:stat_semigroup}.
The other two are obtained in the same way, using
$\mathbb{P}S_U(t)=S_U(t)\mathbb{P}$,
$\mathbb{P}^2=\mathbb{P}$, and the boundedness of
$\mathbb{P}S_U(t)$ on $L^6$ from \eqref{eq:SU_Lq}.
The tails of these absolutely convergent integrals tend to zero
in $L^{3/2}$, respectively $L^6$, which proves
\eqref{eq:stat_limits}.
\end{proof}

\begin{lemma}\label{lem:convergence}
Let $C_{*},\epsilon_{1}$ be as in Lemma~\ref{lem:eventual}, let $\ell_{U},\Lambda_{0}$ be as in Lemma~\ref{lem:profile}, and set
\begin{equation}\label{def:Lambda}
\Lambda:=\min\Big\{\epsilon_{1},\ \Lambda_{0},\ \frac{\ell_{U}}{C_{*}}\Big\}.
\end{equation}
If $\phi_{0}M\le\Lambda$, then, with $(\bar R,\bar Q,\bar U)$ in Lemma~\ref{lem:profile},
\begin{equation}\label{eq:convergence}
\lim_{\tau\to\infty}\Big(\|R(\cdot,\tau)-\bar R\|_{L^\frac{3}{2}}+\|Q(\cdot,\tau)-\bar Q\|_{L^\frac{3}{2}}+\|U(\cdot,\tau)-\bar U\|_{L^6}\Big)=0.
\end{equation}
\end{lemma}
\begin{proof}
Set
\[
\begin{aligned}
D&:=\limsup_{\tau\to\infty}\|(R-\bar R)(\tau)\|_{L^\frac{3}{2}},\quad
{V}:=\limsup_{\tau\to\infty}\|(Q-\bar Q)(\tau)\|_{L^\frac{3}{2}},\\
W&:=\limsup_{\tau\to\infty}\|(U-\bar U)(\tau)\|_{L^6},
\end{aligned}
\]
which are finite by Lemma~\ref{UNIFBDRQU}. By \eqref{eq:eventual_U6} and \eqref{def:Lambda},
\begin{equation}\label{eq:nuprime}
\limsup_{\tau\to\infty}\|U(\cdot,\tau)\|_{L^6}\le C_{*}\phi_{0}M\le\ell_{U},
\end{equation}
while $\|\bar R\|_{L^{3/2}}\le\ell_{R}$ and $\|\bar U\|_{L^6}\le\ell_{U}$ by Lemma~\ref{lem:profile}.
Fix $\tau_{0}>0$. Substituting $\sigma=\tau-s$ in the integrals
of \eqref{eq:stat_semigroup} with $t=\tau-\tau_{0}$ and subtracting
these identities from \eqref{eq:mild_op}, we obtain, by the
bilinearity of $\mathcal{M}$ and $\mathcal{N}$, for $\tau\ge\tau_{0}$,
\begin{equation}\label{eq:diff_eqs}
\begin{aligned}
(R-\bar R)(\tau)
&=S_{R}(\tau-\tau_{0})(R-\bar R)(\tau_{0})
+\mathcal{M}_{\tau_{0}}[R-\bar R,U](\tau)\\
&\quad+\mathcal{M}_{\tau_{0}}[\bar R,U-\bar U](\tau)
-\mathcal{P}_{1}^{\tau_{0}}(\tau),\\
(U-\bar U)(\tau)
&=\mathbb{P}S_{U}(\tau-\tau_{0})(U-\bar U)(\tau_{0})
+\mathcal{L}_{\tau_{0}}[R-\bar R](\tau)\\
&\quad+\mathcal{N}_{\tau_{0}}[U-\bar U,U](\tau)
+\mathcal{N}_{\tau_{0}}[\bar U,U-\bar U](\tau),\\
(Q-\bar Q)(\tau)
&=S_{R}(\tau-\tau_{0})(Q-\bar Q)(\tau_{0})
+\mathcal{M}_{\tau_{0}}[Q-\bar Q,U](\tau)\\
&\quad+\mathcal{M}_{\tau_{0}}[\bar Q,U-\bar U](\tau)
-\mathcal{P}_{2}^{\tau_{0}}(\tau).
\end{aligned}
\end{equation}
 By Lemma~\ref{2NDMOMGRO} and H\"older's inequality, $R(\tau_{0})$ and $Q(\tau_{0})$ belong to $L^1$ with finite first moments, and $\int R(\tau_{0}) dy=M$, $\int Q(\tau_{0}) dy=:m(\tau_{0})$, where $m(\tau_{0})\searrow M_{\infty}$ as $\tau_{0}\to\infty$ by \eqref{eq4_UNIFBDRQU}. 
 Hence, by Lemma~\ref{lem:SR_asymp} and \eqref{eq:stat_limits},
as $\tau\to\infty$,
\[
\begin{aligned}
S_{R}(\tau-\tau_{0})(R-\bar R)(\tau_{0})
&\to0,\\
S_{R}(\tau-\tau_{0})(Q-\bar Q)(\tau_{0})
&\to\big(m(\tau_{0})-M_{\infty}\big)G
\end{aligned}
\quad\text{ in }\,L^\frac{3}{2},
\]
and, by \eqref{eq:SU_Lq} with $(p,q)=(2,6)$ applied to
$U(\tau_{0})$ and by \eqref{eq:stat_limits} applied to $\bar U$,
\[
\|\mathbb{P}S_{U}(\tau-\tau_{0})(U-\bar U)(\tau_{0})\|_{L^{6}}
\to0.
\]
By \eqref{eq:SR_div} with $(p,q)=(\frac{6}{5},\frac{3}{2})$,
H\"older's inequality, \eqref{cond_S}, and
Lemmas~\ref{UNIFBDRQU} and~\ref{lem:tail},
\[
\|\mathcal{P}_{1}^{\tau_{0}}(\tau)\|_{L^\frac{3}{2}}
\le C\int_{\tau_{0}}^{\tau}
\mathcal{T}_{R}(\tau-\sigma)e^{-\frac{3}{2}\sigma} d\sigma
\to0
\]
as $\tau\to\infty$.
For $\mathcal{P}_{2}^{\tau_{0}}$ we use \eqref{eq:SR_Lq}
with $(p,q)=(1,\frac{3}{2})$ and
$\|RQ\|_{L^{1}}\le\|R\|_{L^{\infty}}\|Q\|_{L^{1}}\le C$
by Lemma~\ref{UNIFBDRQU} to obtain
\[
\|\mathcal{P}_{2}^{\tau_{0}}(\tau)\|_{L^\frac{3}{2}}
\le C\int_{\tau_{0}}^{\tau}
e^{\frac{1}{2}(\tau-\sigma)}
(e^{\tau-\sigma}-1)^{-\frac{1}{2}}
e^{-\frac{1}{2}\sigma} d\sigma
\le Ce^{-\frac{1}{2}\tau_{0}},
\]
uniformly in $\tau\ge\tau_{0}>0$.
 We take the limit superior $\tau\to\infty$ in \eqref{eq:diff_eqs}, estimating the Duhamel terms by \eqref{eq:kernelbounds} and Lemma~\ref{lem:tail}. For instance,
 \[
\limsup_{\tau\to\infty}
\|\mathcal{M}_{\tau_{0}}[R-\bar R,U](\tau)\|_{L^\frac{3}{2}}
\le K_{3}D\limsup_{\tau\to\infty}\|U(\cdot,\tau)\|_{L^{6}}.
\]
Proceeding in the same way for the other terms and using
\eqref{eq:nuprime}, $\|\bar R\|_{L^{3/2}}\le\ell_{R}$,
$\|\bar U\|_{L^{6}}\le\ell_{U}$ and \eqref{eq:smallness},
we arrive at
\[
\begin{aligned}
W&\le \phi_{0}K_1D+\frac{1}{2}W,\qquad
D\le K_{3}\ell_{U}D+K_{3}\ell_{R}W,\\
{V}&\le K_G\big(m(\tau_{0})-M_{\infty}\big)
+Ce^{-\frac{1}{2}\tau_{0}}
+\frac{1}{4}{V}+K_{3}\|\bar Q\|_{L^\frac{3}{2}}W.
\end{aligned}
\]
The first inequality gives $W\le2\phi_{0}K_1D$. Plugging this into the second and using \eqref{def:radii} and \eqref{eq:smallness},
\[
D\le\big(K_{3}\ell_{U}+2\phi_{0}K_1K_{3}\ell_{R}\big)D=2K_{3}\ell_{U}D\le\frac{1}{2}D,
\]
so $D=0$ and then $W=0$. Finally, the third inequality becomes ${V}\le\frac{4}{3}\big[K_G(m(\tau_{0})-M_{\infty})+Ce^{-\tau_{0}/2}\big]$ for every $\tau_{0}>0$. Since ${V}$ does not depend on $\tau_{0}$, letting $\tau_{0}\to\infty$ gives ${V}=0$.
\end{proof}

\subsection*{Proof of Theorem~\ref{THM3}}
Let $\Lambda$ be given by \eqref{def:Lambda} and assume $\phi_{0}M\le\Lambda$. Let $(\bar R,\bar Q,\bar U)$ be the profile of Lemma~\ref{lem:profile}, which solves \eqref{prof-RU1} in the sense of Lemma~\ref{lem:profile}. By \eqref{DEFRCU}, the asserted asymptotics read for $\tau\to\infty$
\begin{equation}\label{eq:thm3_rescaled}
\|R(\cdot,\tau)-\bar R\|_{L^{\infty}}+\|Q(\cdot,\tau)-\bar Q\|_{L^{\infty}}+\|U(\cdot,\tau)-\bar U\|_{L^{\infty}}\to0,
\end{equation}
and Lemma~\ref{lem:convergence} provides the convergence in $L^{3/2}$, respectively $L^6$. 
To show \eqref{eq:thm3_rescaled}, we use the higher-order decay estimates of Lemma~\ref{lem_higher_order1}.
By \eqref{DEFRCU}, the estimates \eqref{eq_higher}--\eqref{eq2_higher} together with $\|\nabla u\|_{L^4}\le C\|\omega\|_{L^4}$ give
\begin{equation}\label{eq:rescaled_higher}
\sup_{\tau>0}\big(\|\nabla_{y}R(\cdot,\tau)\|_{L^4}+\|\Delta_{y}Q(\cdot,\tau)\|_{L^2}+\|\nabla_{y}U(\cdot,\tau)\|_{L^4}\big)\le C.
\end{equation}
Since $R(\tau)\to\bar R$ in $L^{3/2}$ while $\nabla_{y}R(\tau)$ is bounded in $L^4$, $\nabla_{y}\bar R\in L^4$ with $\|\nabla_{y}\bar R\|_{L^4}\le C$ by weak lower semicontinuity. In the same way $\Delta_{y}\bar Q\in L^2$ and $\nabla_{y}\bar U\in L^4$, with the bound \eqref{eq:rescaled_higher}. The Gagliardo--Nirenberg inequalities
\[
\begin{aligned}
\|R(\tau)-\bar{R}\|_{L^\infty}
&\le
C\|R(\tau)-\bar{R}\|_{L^\frac{3}{2}}^\frac{1}{9}
\|\nabla_y(R(\tau)-\bar{R})\|_{L^4}^\frac{8}{9},\\
\|Q(\tau)-\bar{Q}\|_{L^\infty}
&\le
C\|Q(\tau)-\bar{Q}\|_{L^\frac{3}{2}}^\frac{1}{5}
\|\Delta_y(Q(\tau)-\bar{Q})\|_{L^2}^\frac{4}{5},\\
\|U(\tau)-\bar{U}\|_{L^\infty}
&\le
C\|U(\tau)-\bar{U}\|_{L^6}^\frac{1}{3}
\|\nabla_y(U(\tau)-\bar{U})\|_{L^4}^\frac{2}{3},
\end{aligned}
\]
together with \eqref{eq:convergence} and \eqref{eq:rescaled_higher}, yield \eqref{eq:thm3_rescaled}.

It remains to verify the properties of the profile stated in Theorem~\ref{THM3}. Since $R(\tau)\ge0$ and $R(\tau)\to\bar R$ in $L^{3/2}$, we have $\bar R\ge0$. Similarly, $\bar Q\ge0$. For $K>0$, H\"older's inequality gives $\|R(\tau)-\bar R\|_{L^1(B_{K})}\le|B_{K}|^{1/3}\|R(\tau)-\bar R\|_{L^{3/2}}\to0$, while \eqref{momgro_RQ} yields $\int_{\{|y|\ge K\}}R(\tau) dy\le K^{-2}\int_{\R^3}|y|^{2}R(\tau) dy\le CK^{-2}$ uniformly in $\tau$. Hence, by \eqref{eq3_UNIFBDRQU},
\[
M-CK^{-2}\le\int_{B_{K}}\bar R dy=\lim_{\tau\to\infty}\int_{B_{K}}R(\tau) dy\le M,
\]
and letting $K\to\infty$ gives $\bar R\in L^1$ with $\int_{\R^3}\bar R dy=M$. The same argument with \eqref{eq4_UNIFBDRQU} in place of \eqref{eq3_UNIFBDRQU} gives $\int_{\R^3}\bar Q dy=M_{\infty}$, where $M_{\infty}>0$ by Lemma~\ref{UNIFBDRQU}.  Finally, if $\bar U\equiv0$, then $\mathcal{M}[\bar{R},\bar{U}]=0$, so \eqref{eq:stat_R} gives $\bar{R}=MG$, and \eqref{eq:stat_U} gives $0=\mathcal{L}[MG]=\phi_{0} M\mathbb{P}(G\e_{3})$. Since $\phi_{0} M>0$, this forces $\mathbb{P}(G\e_{3})=0$, which is impossible since $\nabla_y\times(G\e_{3})\not\equiv0$. \qed

\appendix
\section{Proofs of auxiliary results}\label{appendix}

We first prove Proposition~\ref{local}.
We then establish the higher-order decay estimates in
Lemma~\ref{lem_higher_order1} and verify the properties of the
rescaled semigroups stated in Lemma~\ref{lem:OU}.

\subsection{Local well-posedness and blow-up criterion}\label{app:local}

\begin{proof}[Proof of Proposition~\ref{local}]
Local existence and uniqueness can be proved as in
\cite[Section~2.1]{chae2012Existencesmooth}, using Sobolev product
and composition estimates under \eqref{cond_S} to treat the tensor-valued chemotactic flux.
The maximum principle gives $\rho\ge0$ and
$0\le c\le\|c_0\|_{L^\infty}$.

We next prove \eqref{blowup}; the corresponding scalar-sensitivity
criterion is given in \cite[Theorem~1]{chae2014GlobalExistence}.
Suppose that $T_*:=T_{\max}<\infty$ and
\[
\sup_{0<t<T_*}
\big(\|\rho(\cdot,t)\|_{L^2}+\|u(\cdot,t)\|_{L^6}\big)<\infty.
\]
The Duhamel formula for $c$ and the heat semigroup estimates give
\[
\begin{aligned}
\|\nabla c(\cdot,t)\|_{L^4}
&\le C+C\int_0^t\Big[
(t-s)^{-\frac{7}{8}}\|\rho(\cdot,s)\|_{L^2}
+(t-s)^{-\frac{3}{4}}\|u(\cdot,s)\|_{L^6}
\|\nabla c(\cdot,s)\|_{L^4}\Big] ds\\
&\le C+C\int_0^t(t-s)^{-\frac{3}{4}}
\|\nabla c(\cdot,s)\|_{L^4} ds.
\end{aligned}
\]
For $\lambda>0$ and $0<T<T_*$, we multiply by $e^{-\lambda t}$
and take the supremum over $0<t<T$ to obtain
\[
\sup_{0<t<T}e^{-\lambda t}\|\nabla c(\cdot,t)\|_{L^4}
\le C+C\lambda^{-\frac{1}{4}}
\sup_{0<t<T}e^{-\lambda t}\|\nabla c(\cdot,t)\|_{L^4}.
\]
Choosing $\lambda$ sufficiently large, absorbing the last term,
and letting $T\nearrow T_*$, we obtain
\[
\sup_{0<t<T_*}\|\nabla c(\cdot,t)\|_{L^4}
\le 2Ce^{\lambda T_*}<\infty.
\]
Testing the density equation by $\rho^3$ and using the boundedness
of $S$ and the Gagliardo--Nirenberg inequality, we obtain
\[
\frac{d}{dt}\|\rho\|_{L^4}^4
+\|\nabla(\rho^2)\|_{L^2}^2
\le C\|\nabla c\|_{L^4}^8\|\rho\|_{L^4}^4.
\]
Hence $\rho\in L^\infty(0,T_*;L^4)$.
Since $\rho\nabla\phi\in L^\infty(0,T_*;L^2)$,
Duhamel's formula for $u$ and the Stokes semigroup estimates give
\[
\|u(\cdot,t)\|_{L^{12}}
\le C+C\int_0^t\Big[
(t-s)^{-\frac{7}{8}}\|u(\cdot,s)\|_{L^6}^2
+(t-s)^{-\frac{5}{8}}\|\rho(\cdot,s)\|_{L^2}\Big] ds
\le C.
\]
Using this bound in the Duhamel formula, we obtain
\[
\|u(\cdot,t)\|_{L^\infty}
\le C+C\int_0^t(t-s)^{-\frac{3}{4}}
\Big(\|u(\cdot,s)\|_{L^{12}}^2+\|\rho(\cdot,s)\|_{L^2}\Big) ds
\le C.
\]
It follows that $\rho c$ and $u\cdot\nabla c$ are bounded in
$L^\infty(0,T_*;L^4)$, so the heat semigroup estimates yield
$\nabla c\in L^\infty(0,T_*;L^\infty)$.
Applying the same estimates to the density equation gives
$\rho\in L^\infty(0,T_*;L^\infty)$, because
$\rho(u+S\nabla c)\in L^\infty(0,T_*;L^4)$.
Under these bounds, Sobolev product and composition estimates imply
\[
\|\rho S(x,\rho,c)\nabla c\|_{H^{m-1}}
\le C\big(\|\rho\|_{H^{m-1}}+\|c\|_{H^m}\big)
\]
with $C$ depending only on $m$, $\|S\|_{W^{m,\infty}}$,
and the $L^\infty(0,T_*;L^\infty)$-norms of $\rho$, $c$, and $\nabla c$. 
Using this estimate and \eqref{cond_phi} in the $H^{m-1}$ 
estimate for $\rho$ and the $H^m$  estimates for $c$ and $u$,
we obtain a uniform bound in $X_m$ on $(0,T_*)$ by Gr\"onwall's
inequality.
The local existence theorem then allows the solution to be extended beyond $T_*$,
a contradiction.

To verify preservation of axisymmetry, let $\mathcal{R}_\alpha$
be the rotation matrix around the $z$-axis by angle
$\alpha\in[0,2\pi)$, and define
\[
\rho_\alpha(x,t):=\rho(\mathcal{R}_\alpha x,t),\quad
c_\alpha(x,t):=c(\mathcal{R}_\alpha x,t),\quad
u_\alpha(x,t):=\mathcal{R}_\alpha^T u(\mathcal{R}_\alpha x,t).
\]
Setting $y=\mathcal{R}_\alpha x$ and using \eqref{cond_S2}
and \eqref{cond_phi}, we obtain
Setting $y=\mathcal{R}_\alpha x$ and using \eqref{cond_S2}
and \eqref{cond_phi}, we obtain
\[
\begin{aligned}
&\nabla_x\cdot
(\rho_\alpha S(x,\rho_\alpha,c_\alpha)\nabla_x c_\alpha)(x,t)
=\nabla_y\cdot(\rho S(y,\rho,c)\nabla_y c)(y,t),\\
&\rho_\alpha(x,t)\nabla_x\phi(x)
=\rho(y,t)\mathcal{R}_\alpha^T\nabla_y\phi(y)
=\mathcal{R}_\alpha^T(\rho\nabla\phi)(y,t).
\end{aligned}
\]
Consequently, $(\rho_\alpha,c_\alpha,u_\alpha)$ solves
\eqref{main} with pressure
$p_\alpha(x,t):=p(\mathcal{R}_\alpha x,t)$.
Since the initial data are axisymmetric, uniqueness implies
$(\rho_\alpha,c_\alpha,u_\alpha)\equiv(\rho,c,u)$.
Hence the solution remains axisymmetric.

Finally, since $\phi=\phi(r,z)$, the forcing term
$\rho\nabla\phi$ has no azimuthal component.
The azimuthal velocity $u^\theta$ therefore satisfies
\[
\partial_t u^\theta
+u^r\partial_r u^\theta
+u^z\partial_z u^\theta
+\frac{u^r}{r}u^\theta
=\left(\Delta-\frac{1}{r^2}\right)u^\theta.
\]
On every interval $(0,T)$ with $T<T_{\max}$,
$\|u^r/r\|_{L^\infty}\le C\|\nabla u\|_{L^\infty}$
is bounded by the local regularity.
Since $u_0^\theta=0$, an $L^2$-estimate and Gr\"onwall's
inequality imply $u^\theta\equiv0$ on $(0,T_{\max})$.
\end{proof}

\subsection{Higher-order decay estimates}\label{appendix:higher_order}

\begin{proof}[Proof of Lemma~\ref{lem_higher_order1}]
The estimate \eqref{eq2_higher} has already been established in
\eqref{eq_gravity_omega_L4}. It therefore remains to prove the two estimates
in \eqref{eq_higher}.

We first estimate $\Delta c$. Applying $\Delta$ to the equation for $c$,
testing the resulting equation by $\Delta c$, and integrating by parts, we
obtain
\[
\begin{aligned}
\frac{1}{2}\frac{d}{dt}\|\Delta c\|_{L^2}^2
+\|\nabla\Delta c\|_{L^2}^2
=
\int_{\R^3}\nabla(u\cdot\nabla c)\cdot\nabla\Delta c dx+\int_{\R^3}\nabla(\rho c)\cdot\nabla\Delta c dx.
\end{aligned}
\]
Applying the divergence-free condition $\nabla\cdot u=0$, we estimate the right-hand side using the Calder\'on--Zygmund  and H\"older's inequalities to obtain
\[
\begin{aligned}
    &\int_{\R^3} \nabla(u\cdot\nabla c)\cdot\nabla\Delta c dx+\int_{\R^3} \nabla(\rho c)\cdot\nabla\Delta c dx \\
    &\quad=\int_{\R^3} \big((u\cdot\nabla)\nabla c\cdot\nabla\Delta c+\nabla u\cdot\nabla c\cdot\nabla\Delta c+\nabla\rho\cdot c\cdot\nabla\Delta c+\rho\nabla c\cdot\nabla\Delta c\big) dx \\
    &\quad\le C \|\nabla u\|_{L^2}\|\Delta c\|_{L^4}^2+\|\nabla u\|_{L^2}\|\nabla c\|_{L^\infty}\|\nabla\Delta c\|_{L^2}+\|\nabla\rho\|_{L^2}\|c\|_{L^\infty}\|\nabla\Delta c\|_{L^2}\\
    &\qquad+\|\rho\|_{L^\infty}\|\nabla c\|_{L^2}\|\nabla\Delta c\|_{L^2}.
\end{aligned}
\]
By the Gagliardo--Nirenberg estimates
\[
\|\Delta c\|_{L^4}^2
\le
C\|\nabla\Delta c\|_{L^2}^{7/4}
\|\nabla c\|_{L^2}^{1/4}\quad\text{ and }\quad
\|\nabla c\|_{L^\infty}
\le
C\|\nabla\Delta c\|_{L^2}^{3/4}
\|\nabla c\|_{L^2}^{1/4},
\]
and applying Young's inequality, we find
\[
\begin{aligned}
\frac{d}{dt}\|\Delta c\|_{L^2}^2
+\|\nabla\Delta c\|_{L^2}^2
\le
C\|\nabla u\|_{L^2}^8\|\nabla c\|_{L^2}^2+C\|\nabla\rho\|_{L^2}^2\|c\|_{L^\infty}^2
+C\|\rho\|_{L^\infty}^2\|\nabla c\|_{L^2}^2.
\end{aligned}
\]
Using $\|\nabla u\|_{L^2}=\|\omega\|_{L^2}$ together with
\eqref{eq2_t2lem_vorticity}, \eqref{t4lem1_eq1},
\eqref{eq1_lem2-2n}, \eqref{eq4_lem2-2n}, and
\eqref{eq1_lem_rho_Linfty}, we thus obtain
\begin{equation}\label{eq:Delta_c_energy_decay}
\frac{d}{dt}\|\Delta c\|_{L^2}^2
+\|\nabla\Delta c\|_{L^2}^2
\le
C(1+t)^{-\frac{9}{2}}.
\end{equation}
Multiplying \eqref{eq:Delta_c_energy_decay} by $(1+t)^4$
and using integration by parts, \eqref{eq4_lem2-2n},
and Young's inequality, we obtain
\[
\frac{d}{dt}
\left[(1+t)^4\|\Delta c\|_{L^2}^2\right]
+\frac{1}{2}(1+t)^4\|\nabla\Delta c\|_{L^2}^2
\le
C(1+t)^{-\frac{1}{2}}.
\]
Integration over $(0,t)$ yields
\begin{equation}\label{eq:Delta_c_decay}
\|\Delta c(\cdot,t)\|_{L^2}
\le C(1+t)^{-\frac{7}{4}}
\quad\text{ for all }\,t>0.
\end{equation}

We next prove the decay estimate for $\nabla\rho$ in $L^4$. For
$T_0>1$, set
$
\mathcal A(T_0)
:=
\sup_{0\le t\le T_0}
(1+t)^\frac{13}{8}\|\nabla\rho(\cdot,t)\|_{L^4}.
$
The Duhamel formula
gives
\begin{equation}\label{eq:grad_rho_duhamel}
\begin{aligned}
\nabla\rho(\cdot,t)
=&\nabla e^{t\Delta}\rho_0
-\int_0^t\nabla e^{(t-s)\Delta}
(u\cdot\nabla\rho)(\cdot,s) ds-\int_0^t\nabla e^{(t-s)\Delta}
\nabla\cdot(\rho S\nabla c)(\cdot,s) ds.
\end{aligned}
\end{equation}
The heat semigroup estimates imply
\[
\begin{aligned}
\|\nabla e^{t\Delta}\rho_0\|_{L^4}
&\le
C\min\Big\{
\|\nabla\rho_0\|_{L^4},
t^{-\frac{13}{8}}\|\rho_0\|_{L^1}
\Big\}\le C(1+t)^{-\frac{13}{8}}.
\end{aligned}
\]
We fix
$t\in[1,T_0]$ and split each integral in
\eqref{eq:grad_rho_duhamel} over $(0,t/2)$ and $(t/2,t)$.

On $(0,t/2)$, we use $u\cdot\nabla\rho=\nabla\cdot(u\rho)$ and the
$L^1$--$L^4$ estimate for $\nabla^2e^{(t-s)\Delta}$. By
\eqref{eq1_t2lem_decays} and \eqref{eq2_t2lem_decays},
\[
\|u(\cdot,s)\rho(\cdot,s)\|_{L^1}
\le
\|u(\cdot,s)\|_{L^2}\|\rho(\cdot,s)\|_{L^2}
\le C(1+s)^{-\frac{1}{2}}.
\]
Hence
\[
\begin{aligned}
&\int_0^\frac{t}{2}
\|\nabla^2e^{(t-s)\Delta}(u\rho)(\cdot,s)\|_{L^4} ds\le
C\int_0^\frac{t}{2}
(t-s)^{-\frac{17}{8}}(1+s)^{-\frac{1}{2}} ds
\le C(1+t)^{-\frac{13}{8}}.
\end{aligned}
\]
Similarly, by \eqref{eq1_t2lem_decays}, \eqref{eq4_lem2-2n}, and the
boundedness of $S$,
we have $\|\rho S\nabla c\|_{L^1}\le C(1+s)^{-2}$. 
It follows that
\[
\begin{aligned}
&\int_0^\frac{t}{2}
\|\nabla^2e^{(t-s)\Delta}(\rho S\nabla c)(\cdot,s)\|_{L^4} ds\le
C\int_0^\frac{t}{2}
(t-s)^{-\frac{17}{8}}(1+s)^{-2} ds
\le C(1+t)^{-\frac{17}{8}}.
\end{aligned}
\]
We next consider $(t/2,t)$. By \eqref{eq1_thm3} and
\eqref{t4lem1_eq1},
$\|u\cdot\nabla\rho\|_{L^2}\le C(1+s)^{-\frac{7}{4}}$.
The $L^2$--$L^4$ estimate for $\nabla e^{(t-s)\Delta}$ therefore gives
\[
\begin{aligned}
&\int_\frac{t}{2}^t
\|\nabla e^{(t-s)\Delta}(u\cdot\nabla\rho)(\cdot,s)\|_{L^4} ds\le C\int_\frac{t}{2}^t
(t-s)^{-\frac{7}{8}}(1+s)^{-\frac{7}{4}} ds
\le C(1+t)^{-\frac{13}{8}}.
\end{aligned}
\]
To estimate the chemotactic term on $(t/2,t)$, we expand the divergence.
By \eqref{cond_S},
\begin{equation}\label{eq:chemotaxis_div_pointwise}
\begin{aligned}
|\nabla\cdot(\rho S\nabla c)|
\le C\Big(&
(1+\rho)|\nabla\rho||\nabla c|
+\rho|\nabla c|
+\rho|\nabla c|^2
+\rho|\nabla^2c|
\Big).
\end{aligned}
\end{equation}
Using \eqref{t4lem1_eq1}, \eqref{eq1_lem_rho_Linfty},
\eqref{eq4_lem2-2n}, \eqref{t2eq1_nablac_L4},
\eqref{eq:Delta_c_decay}, and the definition of $\mathcal A(T_0)$,
together with H\"older's and the Gagliardo--Nirenberg inequalities,
we obtain from \eqref{eq:chemotaxis_div_pointwise}
\begin{equation}\label{eq:chemotaxis_div_L2}
\begin{aligned}
\|\nabla\cdot(\rho S\nabla c)\|_{L^2}
&\le
C\|\nabla\rho\|_{L^2}^\frac{1}{3}
\|\nabla\rho\|_{L^4}^\frac{2}{3}
\|\Delta c\|_{L^2}+
C\|\rho\|_{L^\infty}
\big(
\|\nabla c\|_{L^2}
+\|\nabla c\|_{L^4}^2
+\|\Delta c\|_{L^2}
\big)\\
&\le
C\mathcal A(T_0)^\frac{2}{3}
(1+s)^{-\frac{13}{4}}
+C(1+s)^{-\frac{11}{4}}.
\end{aligned}
\end{equation}
Applying the $L^2$--$L^4$ estimate for
$\nabla e^{(t-s)\Delta}$ and using \eqref{eq:chemotaxis_div_L2}, we obtain
\[
\int_\frac{t}{2}^t
\|\nabla e^{(t-s)\Delta}
\nabla\cdot(\rho S\nabla c)(\cdot,s)\|_{L^4} ds\le
C\mathcal A(T_0)^\frac{2}{3}(1+t)^{-\frac{25}{8}}
+C(1+t)^{-\frac{21}{8}}.
\]
Combining the above estimates in \eqref{eq:grad_rho_duhamel}, we find
\[
\|\nabla\rho(\cdot,t)\|_{L^4}
\le
C(1+t)^{-\frac{13}{8}}
+C\mathcal A(T_0)^\frac{2}{3}(1+t)^{-\frac{25}{8}}
\]
for all $t\in[1,T_0]$. Together with the bound on $(0,1]$, this implies
$
\mathcal A(T_0)
\le
C+C\mathcal A(T_0)^\frac{2}{3}.
$
By Young's inequality,
$C\mathcal A(T_0)^{2/3}\le\frac{1}{2}\mathcal A(T_0)+C$, and hence
$\mathcal A(T_0)\le C$, where $C$ is independent of $T_0$. Letting
$T_0\to\infty$, we conclude that
$
\|\nabla\rho(\cdot,t)\|_{L^4}
\le C(1+t)^{-\frac{13}{8}}$
 for all $t>0$.
This proves \eqref{eq_higher} and completes the proof.
\end{proof}

\subsection{Properties of the rescaled semigroups}\label{appendix:semigroups}

\begin{proof}[Proof of Lemma~\ref{lem:OU}]
Recall $\widehat f(\xi):=\int_{\R^3}f(y)e^{-iy\cdot\xi} dy$.
We first prove part~(i). For Schwartz functions, taking Fourier transforms in
\eqref{eq:SR_rep}--\eqref{eq:SU_rep} and using
$\widehat{f(a\,\cdot)}(\xi)=a^{-3}\widehat f(\xi/a)$ with $a=e^{\tau/2}$, we obtain
\begin{align}
\widehat{S_R(\tau)f}(\xi)
&=
e^{-(1-e^{-\tau})|\xi|^2}
\widehat f(e^{-\tau/2}\xi),
\label{eq:SR_fourier_app}\\
\widehat{S_U(\tau)F}(\xi)
&=
e^{-\tau}
e^{-(1-e^{-\tau})|\xi|^2}
\widehat F(e^{-\tau/2}\xi).
\label{eq:SU_fourier_app}
\end{align}
Comparing \eqref{eq:SR_fourier_app} and \eqref{eq:SU_fourier_app} gives $S_U(\tau)=e^{-\tau}S_R(\tau)$ componentwise. Moreover,
using \eqref{eq:SR_fourier_app} and
$(1-e^{-\tau_1})+e^{-\tau_1}(1-e^{-\tau_2})
=1-e^{-(\tau_1+\tau_2)}$,
we obtain
$S_R(0)=\operatorname{Id}$ and $S_R(\tau_1+\tau_2)=S_R(\tau_1)S_R(\tau_2)$.
The corresponding identities for $S_U$ follow from $S_U(\tau)=e^{-\tau}S_R(\tau)$. These semigroup identities extend to $L^p$, $1\le p<\infty$,
by density and the boundedness of $S_R(\tau)$ and $S_U(\tau)$. 

Strong continuity on $L^p$, $1\le p<\infty$, follows from
\eqref{eq:SR_rep}, since $e^{t\Delta}$ is strongly continuous on $L^p$
and the dilations $f\mapsto f(\,\cdot\,e^{\tau/2})$ are bounded on $L^p$
with $\tau\mapsto f(\,\cdot\,e^{\tau/2})$ continuous. Thus $(S_R(\tau))_{\tau\ge0}$
and $(S_U(\tau))_{\tau\ge0}$ are strongly continuous semigroups on $L^p$.
Since the Leray projector $\mathbb{P}$ is a Fourier multiplier with symbol
homogeneous of degree zero, it commutes both with $e^{t\Delta}$ and with
dilations, whence $\mathbb{P}S_U(\tau)=S_U(\tau)\mathbb{P}$ by \eqref{eq:SU_rep}.
Finally, let $f\in\mathcal{S}(\R^3)$, $w(x,t):=[e^{t\Delta}f](x)$ and
$b(y,\tau):=[S_R(\tau)f](y)=e^{\frac{3}{2}\tau}w(e^{\tau/2}y,e^{\tau}-1)$. Differentiating,
\[
\partial_\tau b
=\frac{3}{2}b+\frac{1}{2}y\cdot\nabla_y b+\Delta_y b
=\Delta_y b+\frac{1}{2}\nabla_y\cdot(y b)
=-\mathcal{L}_R b,
\]
and $B:=S_U(\tau)F=e^{-\tau}S_R(\tau)F$ satisfies
$\partial_\tau B=-\mathcal{L}_RB-B=-\mathcal{L}_UB$, since
$\mathcal{L}_U=\mathcal{L}_R+\operatorname{Id}$ componentwise.

For part~(ii), the change of variables $x=e^{\tau/2}y$ in
\eqref{eq:SU_rep} gives
\[
\|S_U(\tau)F\|_{L^q}
=
e^{\frac{1}{2}\tau(1-\frac{3}{q})}
\|e^{t(\tau)\Delta}F\|_{L^q}.
\]
Using the heat-semigroup estimate
$
\|e^{t\Delta}F\|_{L^q}
\le
Ct^{-\frac{3}{2}(\frac{1}{p}-\frac{1}{q})}
\|F\|_{L^p}
$
and the boundedness of $\mathbb P$ on $L^q$, we obtain
\eqref{eq:SU_Lq}. 
For a vector or tensor field $G$, the commutation of spatial derivatives
with the heat semigroup and its gradient estimates give
\[
\|S_U(\tau)\nabla_y\cdot G\|_{L^q}
\le
Ce^{\frac{1}{2}\tau(1-\frac{3}{q})}
(e^\tau-1)^{-\frac{1}{2}-\frac{3}{2}(\frac{1}{p}-\frac{1}{q})}
\|G\|_{L^p}.
\]
The boundedness of $\mathbb P$ on $L^q$ then gives \eqref{eq:SU_div},
while $S_R(\tau)=e^\tau S_U(\tau)$ componentwise yields
\eqref{eq:SR_div}.
Estimate \eqref{eq:SR_Lq} follows in the same
way from the $L^p$--$L^q$ estimate of the heat semigroup, which is valid for
all $1\le p\le q\le\infty$.
\end{proof}

\section*{Acknowledgements}
The work of J. Ahn was supported by the National Research Foundation
of Korea (NRF) under grants RS-2024-00336346 and RS-2025-24523482.
The work of K. Kang was supported by the National Research Foundation
of Korea (NRF) under grant RS-2024-00336346 and RS-2024-00406821.
The work of D. Kim was supported by the Basic Science Research Program
through the National Research Foundation of Korea (NRF), funded by
the Ministry of Education, under grant RS-2024-00450030.

\section*{Disclosure statement}
The authors report there are no competing interests to declare.

\bibliographystyle{plain}
\bibliography{arxiv_ref}

\end{document}